\PassOptionsToPackage{unicode}{hyperref}
\PassOptionsToPackage{hyphens}{url}
\PassOptionsToPackage{dvipsnames,svgnames,x11names}{xcolor}
\documentclass[
  12pt]{article}
\usepackage{amsmath,amssymb}
\usepackage{comment}
\usepackage{iftex}
\usepackage{setspace}
\usepackage{amsmath, amsthm, amssymb,amsbsy,amsfonts,mathrsfs}
\usepackage{amsmath,amsfonts,amssymb}
\usepackage{color}
\usepackage{bm}
\usepackage{pifont}
\usepackage{natbib}
\usepackage{appendix}
\usepackage{float}
\usepackage{graphicx}
\usepackage{enumitem}
\usepackage{multirow}
\usepackage{authblk}
\usepackage[breaklinks=true,colorlinks=true,allcolors=blue]{hyperref}
\usepackage{bookmark}
\usepackage[flushleft]{threeparttable}
\usepackage{algorithm}
\usepackage{algorithmic}
\usepackage{caption}
\usepackage{threeparttable}
\usepackage{subcaption}
\usepackage{amssymb}
\usepackage{diagbox}
\usepackage{graphicx}
\usepackage{latexsym}
\usepackage{amsfonts}
\usepackage{color}
\usepackage{amsmath}
\usepackage{multicol}
\usepackage{float}
\usepackage{ulem}
\usepackage{threeparttable}
\usepackage{multirow}
\usepackage{enumitem}
\usepackage{epstopdf}
\usepackage{bm}
\usepackage{amsmath, amssymb}
\usepackage{algorithm}
\usepackage{algorithmic}
\usepackage{makecell}
\usepackage{rotating} 
\usepackage{float}
\usepackage{subcaption}
\usepackage{tikz}
\usepackage{adjustbox}
\usepackage{caption}
\usepackage{amsmath}
\usepackage{graphicx}
\usepackage{rotating}
\usepackage{pdflscape}
\usepackage{longtable}
\usepackage{multirow}
\usepackage{float}
\usepackage{microtype} 
\usepackage{setspace}
\usepackage{amsmath}
\usepackage{pdfpages}
\usepackage{adjustbox}
\usepackage{makecell}
\usepackage{array}
\usepackage{xr-hyper}
\usepackage{subcaption}
\ifPDFTeX
  \usepackage[T1]{fontenc}
  \usepackage[utf8]{inputenc}
  \usepackage{textcomp} % provide euro and other symbols
\else % if luatex or xetex
  \usepackage{unicode-math}
  \AtBeginDocument{\renewcommand{\boldsymbol}[1]{\symbf{#1}}}
  \defaultfontfeatures{Scale=MatchLowercase}
  \defaultfontfeatures[\rmfamily]{Ligatures=TeX,Scale=1}
\fi
\usepackage{lmodern}
\newtheorem{thm}{Theorem}

\newtheorem{prop}{Proposition}

\newtheorem{remark}{Remark}

\ifPDFTeX\else  
\fi
\IfFileExists{upquote.sty}{\usepackage{upquote}}{}
\IfFileExists{microtype.sty}{% use microtype if available
  \usepackage[]{microtype}
  \UseMicrotypeSet[protrusion]{basicmath} % disable protrusion for tt fonts
}{}
\makeatletter
\@ifundefined{KOMAClassName}{% if non-KOMA class
  \IfFileExists{parskip.sty}{%
    \usepackage{parskip}
  }{% else
    \setlength{\parindent}{0pt}
    \setlength{\parskip}{6pt plus 2pt minus 1pt}}
}{% if KOMA class
  \KOMAoptions{parskip=half}}
\makeatother
\usepackage{xcolor}
\makeatletter
\ifx\paragraph\undefined\else
  \let\oldparagraph\paragraph
  \renewcommand{\paragraph}{
    \@ifstar
      \xxxParagraphStar
      \xxxParagraphNoStar
  }
  \newcommand{\xxxParagraphStar}[1]{\oldparagraph*{#1}\mbox{}}
  \newcommand{\xxxParagraphNoStar}[1]{\oldparagraph{#1}\mbox{}}
\fi
\ifx\subparagraph\undefined\else
  \let\oldsubparagraph\subparagraph
  \renewcommand{\subparagraph}{
    \@ifstar
      \xxxSubParagraphStar
      \xxxSubParagraphNoStar
  }
  \newcommand{\xxxSubParagraphStar}[1]{\oldsubparagraph*{#1}\mbox{}}
  \newcommand{\xxxSubParagraphNoStar}[1]{\oldsubparagraph{#1}\mbox{}}
\fi
\makeatother

\usepackage{longtable,booktabs,array}
\usepackage{calc} % for calculating minipage widths
\usepackage{etoolbox}
\makeatletter
\patchcmd\longtable{\par}{\if@noskipsec\mbox{}\fi\par}{}{}
\makeatother
\IfFileExists{footnotehyper.sty}{\usepackage{footnotehyper}}{\usepackage{footnote}}
\makesavenoteenv{longtable}
\usepackage{graphicx}
\makeatletter
\def\maxwidth{\ifdim\Gin@nat@width>\linewidth\linewidth\else\Gin@nat@width\fi}
\def\maxheight{\ifdim\Gin@nat@height>\textheight\textheight\else\Gin@nat@height\fi}
\makeatother
\setkeys{Gin}{width=\maxwidth,height=\maxheight,keepaspectratio}
\makeatletter
\def\fps@figure{htbp}
\makeatother

\makeatletter
\@ifpackageloaded{caption}{}{\usepackage{caption}}
\AtBeginDocument{%
\ifdefined\contentsname
  \renewcommand*\contentsname{Table of contents}
\else
  \newcommand\contentsname{Table of contents}
\fi
\ifdefined\listfigurename
  \renewcommand*\listfigurename{List of Figures}
\else
  \newcommand\listfigurename{List of Figures}
\fi
\ifdefined\listtablename
  \renewcommand*\listtablename{List of Tables}
\else
  \newcommand\listtablename{List of Tables}
\fi
\ifdefined\figurename
  \renewcommand*\figurename{Figure}
\else
  \newcommand\figurename{Figure}
\fi
\ifdefined\tablename
  \renewcommand*\tablename{Table}
\else
  \newcommand\tablename{Table}
\fi
}
\@ifpackageloaded{float}{}{\usepackage{float}}
\floatstyle{ruled}
\@ifundefined{c@chapter}{\newfloat{codelisting}{h}{lop}}{\newfloat{codelisting}{h}{lop}[chapter]}
\floatname{codelisting}{Listing}

\makeatother
\makeatletter
\@ifpackageloaded{caption}{}{\usepackage{caption}}
\@ifpackageloaded{subcaption}{}{\usepackage{subcaption}}
\makeatother

\ifLuaTeX
  \usepackage{selnolig}  % disable illegal ligatures
\fi
\usepackage[]{natbib}
\usepackage{bookmark}

\IfFileExists{xurl.sty}{\usepackage{xurl}}{} % add URL line breaks if available
\hypersetup{
  pdftitle={Semiparametric Transfer Learning for Estimation and Inference in Cox Models},
  pdfauthor={Sijie Zheng; Yuxi Song; Jeffrey Chiang; Jin Zhou; Hua Zhou; Gang Li},
  pdfkeywords={Convergence rates; Growing-dimensional sieve; One-step inference; Right-censored data; Source-target heterogeneity},
  colorlinks=true,
  linkcolor={blue},
  filecolor={Maroon},
  citecolor={Blue},
  urlcolor={Blue},
  pdfcreator={LaTeX via pandoc}}

\newcommand{\anon}{1}

\begin{document}

\def\spacingset#1{\renewcommand{\baselinestretch}%
{#1}\small\normalsize} \spacingset{1}

%%%%%%%%%%%%%%%%%%%%%%%%%%%%%%%%%%%%%%%%%%%%%%%%%%%%%%%%%%%%%%%%%%%%%%%%%%%%%%

% \if1\anon
% {
%   \title{\bf Cox-SieveTL: Semiparametric Transfer Learning for Cox Models via Sieve Maximum Likelihood}
%   \author{Sijie Zheng\thanks{
%     The authors gratefully acknowledge \textit{please remember to list all relevant funding sources in the version that gives all author information}}\hspace{.2cm}\\
%     Department of Biostatistics, University of California, Los Angeles\\
%     Yuxi Song \\
%     Department of Biostatistics, University of California, Los Angeles \\
%     Jeffrey Chiang \\
%     Department of ?, University of California, Los Angeles \\
%     Jin Zhou \\
%     Department of Biostatistics, University of California, Los Angeles\\
%     Hua Zhou \\
%     Department of Biostatistics, University of California, Los Angeles\\
%     Gang Li \\
%     Department of Biostatistics, University of California, Los Angeles} \\ 
%   \maketitle
% } \fi

\if1\anon
{
  \title{\bf Semiparametric Transfer Learning for Estimation and Inference in Cox Models}
    % \author{
    % Sijie Zheng$^{1}$\thanks{%
    %   These authors have contributed equally to this work.},
    % Yuxi Song$^{1*}$,
    % Jeffrey Chiang$^{2,3}$,
    % Jin Zhou$^{1}$,
    % Hua Zhou$^{1}$,
    % Gang Li$^{1}$ \thanks{%
    %   Corresponding author: Gang Li (\texttt{vli@ucla.edu}).}\\
    % $^{1}$Department of Biostatistics, University of California, Los Angeles\\
    % $^{2}$Department of Neurosurgery, University of California, Los Angeles\\
    % $^{3}$Department of Computational Medicine, University of California, Los Angeles
    % % \\
    % % $^{*}$Corresponding author: vli@ucla.edu
    % }
    \author{%
 \fontsize{13}{15}\selectfont
    Sijie~Zheng\textsuperscript{1}\thanks{%
    These authors contributed equally to this work.},
  Yuxi~Song\textsuperscript{1}\textsuperscript{*},
  Jeffrey~Chiang\textsuperscript{2,3},
  Jin~Zhou\textsuperscript{1},
  Hua~Zhou\textsuperscript{1},
  Gang~Li\textsuperscript{1}\thanks{%
    Corresponding author: Gang Li (\texttt{vli@ucla.edu}).}\\
  \textsuperscript{1}\,Department of Biostatistics, University of California, Los Angeles\\
  \textsuperscript{2}\,Department of Neurosurgery, University of California, Los Angeles\\
  \textsuperscript{3}\,Department of Computational Medicine, University of California, Los Angeles%
}
  \date{}
  \maketitle
} \fi
\if0\anon
{
  \bigskip
  \bigskip
  \bigskip
  \begin{center}
    {\LARGE\bf Title}
\end{center}
  \medskip
} \fi

\bigskip
\begin{abstract}
Transfer learning can improve estimation and inference for a target population by borrowing information from heterogeneous source populations. However, applying this approach to Cox proportional hazards models with continuous-time right-censored data presents challenges, including inefficient transfer of baseline-hazard information across event-time grids, limited theoretical guarantees, and difficulties in privacy-preserving federated implementation. We develop a semiparametric transfer learning framework for Cox regression that jointly borrows regression and baseline hazard information while accommodating source–target heterogeneity. A common sieve representation aligns baseline-hazard parameters across populations, while the additive structure of the sieve-based likelihood facilitates federated computation without global risk-set calculations. We establish convergence rates for estimators of the target regression coefficients and cumulative baseline hazard under a growing-dimensional sieve. We further develop transfer-assisted one-step inference that addresses regularization bias and accommodates nonsparse sieve coefficients, establishing asymptotic theory and valid pointwise and simultaneous inference for the target regression coefficients, cumulative baseline hazard, and conditional survival function. Simulations and a multi-cohort immunotherapy application demonstrate improved estimation accuracy and inferential precision over target-only and competing transfer learning methods, particularly for small target samples and cumulative baseline hazards at later follow-up times.
\end{abstract}

\noindent%
\vfill

\newpage
\spacingset{1}

\section{Introduction}\label{sec-intro}

Modern multi-institutional and multi-cohort studies
increasingly provide opportunities to combine information
across populations for time-to-event analysis.
The Cox proportional hazards model is widely used for
analyzing right-censored survival data, but regression
effects and baseline hazards may differ across populations.
Pooling data without accounting for such heterogeneity
can introduce bias, whereas analyzing the target population
alone may yield imprecise estimation and inference, when its sample size
is small. Transfer learning offers a promising approach
to improving target-population estimation and inference
by borrowing information from related source populations
while accommodating population heterogeneity.

Transfer learning has been extensively studied in machine
learning and statistics
\citep{weiss2016survey,zhuang2020comprehensive, liu2025subpopulation},
with theoretical developments spanning linear and generalized
linear models, graphical models, classification, multitask
learning, and cross-domain regression; see, for example,
\citet{li2023transfer,li2022transfer,tian2023transfer,
cai2021transfer,reeve2021adaptive,hanneke2022no,
tripuraneni2020theory,bastani2021predicting}.
Transfer learning for survival data has also attracted
increasing attention, including tree-based and deep learning
approaches \citep{bellot2019boosting,chai2021adaptive},
methods incorporating external summary information
\citep{chatterjee2016constrained,huang2016efficient,
chen2021combining,sheng2021synthesizing}, and methods
transferring regression effects or predictive information
\citep{li2016transfer,wang2023incorporating,
lu2025adaptive,gu2026prediction, qu2026transsurv}.
Other approaches also leverage baseline-hazard information:
DiscreteKL \citep{wang2021kullback} integrates external
survival prediction models through discrete-time hazard
information, while Trans-Cox-MIC \citep{xie2024transfer}
and TransCox \citep{li2023accommodating} jointly transfer
regression and baseline-hazard information under the
continuous-time Cox model for interval-censored and
right-censored data, respectively. More recently, \citet{liu2026transfer} extended
the TransCox framework to Cox mixture models
to accommodate latent population heterogeneity.

Despite these advances, important challenges remain in
transfer learning for continuous-time Cox models with
right-censored data. First, existing methods may not fully
exploit the temporal information available from source
cohorts. In conventional nonparametric estimation, the
cumulative baseline hazard is represented by increments
at observed event times, which differ across cohorts and
do not yield naturally aligned parameters. For instance,
TransCox transfers cumulative baseline-hazard increments
on the grid of observed target event times, potentially
underutilizing source information at other event times.
Second, rigorous inferential theory for jointly transferring
regression and baseline-hazard information remains limited,
 particularly for
continuous-time cumulative baseline hazards and conditional
survival functions. Third, federated implementation remains challenging
for methods relying on Cox partial likelihood, as
global risk-set calculations complicate
privacy-preserving distributed computation
\citep{lu2025adaptive}.

To address these challenges, we propose Cox-SieveTL,
a sieve-based transfer learning framework for estimation
and inference in continuous-time Cox models with
right-censored data. Our main contributions are threefold.

First, we develop a sieve-based transfer learning framework
that jointly borrows regression and baseline-hazard information
across populations. Unlike existing approaches that transfer
baseline-hazard information through increments at observed
target event times, we approximate the baseline hazards using a common sieve
basis, thereby aligning their parameters across populations
and enabling information transfer beyond the target
event-time grid.  Although
sieve-based methods have been widely used for Cox
models with interval-censored data
\citep{zhang2009adaptive,li2016fitting}, their application
to transfer learning for right-censored Cox models has
received little attention. The common sieve representation
allows us to extend the pooled estimation and target
correction strategy developed for linear and generalized
linear models \citep{li2022transfer,tian2023transfer}
to the Cox setting, with several important distinctions.
Specifically, our procedure allows the sieve dimension
to increase with sample size to reduce baseline-hazard
approximation bias while controlling its growth to
maintain estimation accuracy, uses separate regularization
parameters for the baseline-hazard and regression components,
and introduces dimension-dependent Hessian scaling to
facilitate transfer-assisted inverse-Hessian estimation
for one-step inference on the target regression coefficients
and survival functionals (Section~3.2).

Second, we establish refined convergence rates for the
target regression coefficients and cumulative baseline
hazard under a growing-dimensional sieve representation.
Existing transfer learning theory for linear and generalized
linear models \citep{li2024estimation,tian2023transfer}
typically establishes convergence rates for the full
parameter vector. In our sieve setting, analogous full-vector bounds
involve the growing sieve dimension and do not directly
yield the parametric-rate leading stochastic terms
for the target quantities of interest established in
Theorem~\ref{thm:rate_transferring}. To overcome this difficulty, we develop block-specific
and functional-specific arguments that exploit the
semiparametric structure of the Cox model, yielding
sharper leading stochastic convergence rates for the
target quantities of interest than those obtainable
directly from full-vector bounds, while accounting
for source--target discrepancies and sieve
approximation error.

Third, we develop a sieve-based transfer-assisted one-step
inference framework for the target regression coefficients,
cumulative baseline hazard, and conditional survival function.
Unlike existing transfer learning inference methods for
linear and generalized linear models
\citep{li2024estimation,tian2023transfer}, our framework
accommodates a growing-dimensional baseline-hazard
parameter without requiring sparsity of its sieve coefficients
and provides inference for continuous-time survival functionals.
To address regularization bias and source--target heterogeneity,
we construct one-step estimators using sieve influence functions
and transfer-assisted inverse-Hessian estimation.
We establish asymptotic normality for the regression coefficients,
functional weak convergence for the cumulative baseline hazard
and conditional survival function, and consistency of the
corresponding variance estimators. These results justify
pointwise confidence intervals and Gaussian multiplier-based
simultaneous confidence bands.

An additional appealing feature of Cox-SieveTL is its
compatibility with privacy-preserving federated learning.
The additive structure of the sieve-based full likelihood
allows cohort-specific likelihood, score, and Hessian
contributions to be computed locally and aggregated
without requiring global risk-set calculations, as in
partial-likelihood-based approaches. This facilitates
distributed estimation and inference without
centralizing individual-level data.

Simulation studies demonstrate that Cox-SieveTL improves
estimation accuracy and inferential precision over
target-only estimation and competing transfer learning
methods, particularly for cumulative baseline hazards
at later follow-up times and in small target samples.
In a multi-cohort immunotherapy application, Cox-SieveTL
yields regression estimates consistent with target-only
Cox analysis while providing more precise inference
in smaller cohorts. Notably, it identifies significant
associations between LORIS and overall survival in
breast cancer and mesothelioma that are not detected
by target-only analysis, illustrating the practical
benefits of borrowing information across related
populations.

\begin{comment}
% Long version
Simulation studies show that Cox-SieveTL improves estimation precision over target-only Cox analysis and competing transfer learning methods across various simulation settings. The gains are particularly pronounced for cumulative baseline hazards at later follow-up times, where Cox-SieveTL also reduces the bias observed with TransCox in some settings. The proposed one-step procedure substantially improves inferential precision and pointwise coverage for small target samples, while both pointwise and simultaneous confidence-band coverage approach their nominal levels as the target sample size increases, with the latter generally requiring larger samples for accurate asymptotic approximation. In the multi-cohort immunotherapy application, each
of the 15 cancer types was analyzed in turn as the
target population, with its own pre-selected source
cohorts. Cox-SieveTL generally maintained regression
estimates consistent with target-only analysis while
improving inferential precision in smaller cohorts.
In particular, it identified significant associations
between LORIS and overall survival in breast cancer
and mesothelioma that were not detected by target-only
analysis, illustrating the potential value of
information borrowing across related cancer populations.
\end{comment}

The remainder of the paper is organized as follows. Section~2 introduces the model and estimation procedure. Section~3 develops the asymptotic theory and inference methods. Sections~4 and~5 present simulation studies and the real-data application, respectively. Section~6 concludes with a discussion. Technical assumptions, proofs, and additional numerical results are provided in the Supplementary Material.

\section{Model, Estimation, and Convergence Rates}
\label{sec:estimation}

\subsection{Data and Model}
\label{subsec:data_model}

We consider transfer learning for a Cox model with right-censored outcomes.
For population
\(k\in\{0,1,\ldots,K\}\), let \(T^{(k)}\) and \(C^{(k)}\) denote the event
and censoring times, and let
\(\boldsymbol x^{(k)}\in\mathbb R^L\) be a time-independent
covariate vector. The observed data from population $k$ are
\(O_i^{(k)}=\{\boldsymbol x_i^{(k)},
\widetilde T_i^{(k)},\Delta_i^{(k)}\}\), \(i=1,\ldots,n_k\), where
\(\widetilde T_i^{(k)}=\min\{T_i^{(k)},C_i^{(k)}\}\) and
\(\Delta_i^{(k)}=1\{T_i^{(k)}\le C_i^{(k)}\}\). We index the target population by $0$ and denote the set of
source populations by $\mathcal A=\{1,\ldots,K\}$.
Assume that observations are independent and identically distributed within
each population and independent across populations. For every population
\(k\in\{0,1,\ldots,K\}\), assume that censoring is conditionally
independent of the event time given that population's covariate vector,
\(T^{(k)}\perp C^{(k)}\mid\boldsymbol x^{(k)}\).

For each population \(k\), assume the Cox model
\begin{equation}
\lambda^{(k)}
\left\{
t\mid\boldsymbol x^{(k)}
\right\}
=
\lambda_0^{(k)}(t)
\exp
\left\{
\boldsymbol\beta^{(k)\top}\boldsymbol x^{(k)}
\right\},
\qquad
t >0
%t\in\mathcal T,
\label{eq:cox-hazard-k}
\end{equation}

Here \(\boldsymbol\beta^{(k)}\in\mathcal B
=\{\boldsymbol\beta\in\mathbb R^L:\|\boldsymbol\beta\|_2\le s\}\) for some
\(s>0\), and \(\lambda_0^{(k)}\) is positive and continuous. The inferential
targets are the target regression coefficient
\(\boldsymbol\beta^{(0)}\) and cumulative baseline hazard
\(\Lambda_0^{(0)}(t)=\int_0^t\lambda_0^{(0)}(u)\,du\). We suppress the
superscript \((0)\) for target quantities whenever no confusion arises; in
particular, \(\boldsymbol\beta=\boldsymbol\beta^{(0)}\),
\(\lambda_0(t)=\lambda_0^{(0)}(t)\), and
\(\Lambda_0=\Lambda_0^{(0)}(t)\).

\subsection{Sieve-Based Transfer Learning Estimation}
Our approach uses sieve approximation to represent the baseline
hazard functions in a common finite-dimensional space, aligning
their parameters across the target and source populations to
facilitate transfer learning. This addresses a key challenge
with conventional nonparametric representations, where
baseline-hazard parameters are defined by increments at observed
event times and are not naturally aligned across populations.
Sieve methods approximate infinite-dimensional parameters using
a sequence of finite-dimensional spaces whose dimensions increase
with sample size \citep{Grenander1981,ShenWong1994,Chen2007}.
Although our framework accommodates different sieve representations,
we focus on approximating the log-baseline hazard using B-splines
for simplicity, which ensures positivity of the fitted hazard
function. Alternative representations, such as directly
approximating the baseline hazard using M-splines with nonnegative
coefficients, are also possible.

Specifically, we consider a common fitting interval
$\widetilde{\mathcal T}=[0,\widetilde{\tau}]$ that encompasses
all observed follow-up times across the target and 
source populations. 
Consider a quasi-uniform partition
$0=t_0<t_1<\cdots<t_{K_n}<t_{K_n+1}=\widetilde{\tau}$
of $\widetilde{\mathcal T}$, where $K_n\to\infty$ and
\[
\frac{c}{K_n}
\le t_{j+1}-t_j
\le \frac{C}{K_n},
\qquad j=0,\ldots,K_n,
\]
for some constants $0<c<C<\infty$ independent of $n$.
Let $D_n=\{t_1,\ldots,t_{K_n}\}$ denote the interior knots,
and let $G_n=G_n(D_n,K_n,m)$ be the spline space of order
$m$ on this partition. Following
\citet{zhang2009adaptive,li2016fitting}, let
$\mathbf g_n(t)=(g_{1,n}(t),\ldots,g_{p_n,n}(t))^\top$
be a B-spline basis of $G_n$, with $p_n=K_n+m$.

Under appropriate smoothness conditions,
standard spline approximation theory
\citep[Corollary~6.21, p.~227]{schumaker1981spline}
guarantees the existence of a coefficient vector
$\gamma_n\in\mathbb R^{p_n}$ such that
\[
\sup_{t\in\widetilde{\mathcal T}}
\left|\log\lambda_0(t)-\boldsymbol\gamma_n^\top \boldsymbol g_n(t)\right|
=O(p_n^{-\alpha}),
\]
where $\alpha>2$ is the smoothness parameter specified
in Assumption~\ref{ASS:p} in the Supplementary Material.

%The sieve representation is required to approximate the target baseline hazard at this rate; for the source populations, only bounded log baseline hazards are assumed.  Source spline anchor coefficients may be chosen bounded, without a source approximation-rate requirement. Because the partition, spline basis, and sieve dimension depend on \(n\), the coefficient vectors generally also depend on \(n\). We retain the subscript \(n\) for the spline basis and sieve coefficients.

For the target population, write
\(\boldsymbol\gamma_n=\boldsymbol\gamma_n^{(0)}\), and define
\(\boldsymbol\theta=(\boldsymbol\gamma_n^\top,\boldsymbol\beta^\top)^\top
\in\mathbb R^{d_n}\), where \(d_n=p_n+L\).
Our transfer learning procedure consists of two steps.
In the first step, we fit a working sieve Cox model to the pooled
target and source data to obtain an initial estimator that
borrows information across populations. In the second step,
we use the target data to correct for potential
source--target heterogeneity in both the regression
coefficients and baseline hazard.

Specifically, let
$n_{\mathcal A}=\sum_{k\in\mathcal A}n_k$ denote the total
source sample size, $N=n_0+n_{\mathcal A}$ the combined
sample size, and $\alpha_k=n_k/N$ for
$k\in\{0\}\cup\mathcal A$.
The pooled estimator is defined as
\begin{equation}
\label{eq:opt_transfer}
\widehat{\boldsymbol\theta}^{\mathcal A}
=
\arg\min_{\boldsymbol\theta\in\mathbb R^{d_n}}
L_{\mathcal A}(\boldsymbol\theta),
\qquad
L_{\mathcal A}(\boldsymbol\theta)
=
\sum_{k\in\{0\}\cup\mathcal A}
\alpha_k L^{(k)}(\boldsymbol\theta),
\end{equation}
where $L^{(k)}(\boldsymbol\theta)$ is the average negative
sieve log-likelihood for population $k$, given by
\begin{equation}
\label{eq:loss_population}
L^{(k)}(\boldsymbol\theta)
=
-\frac{1}{n_k}
\sum_{i=1}^{n_k}
\ell^{(k)}(O_i^{(k)};\boldsymbol\theta),
\end{equation}
with
\begin{equation}
\begin{aligned}
\ell^{(k)}(O_i^{(k)};\boldsymbol\theta)
={}&
\Delta_i^{(k)}
\left\{
\boldsymbol\gamma_n^\top
\mathbf g_n(\widetilde T_i^{(k)})
+
\boldsymbol\beta^\top\mathbf x_i^{(k)}
\right\}\\
&-
\exp\left\{
\boldsymbol\beta^\top\mathbf x_i^{(k)}
\right\}
\int_0^{\widetilde T_i^{(k)}}
\exp\left\{
\boldsymbol\gamma_n^\top\mathbf g_n(t)
\right\}\,dt.
\end{aligned}
\end{equation}

To account for source--target heterogeneity, we introduce
a target-specific correction
$\boldsymbol\delta
=(\boldsymbol\zeta^\top,\boldsymbol\eta^\top)^\top$,
where $\boldsymbol\zeta\in\mathbb R^{p_n}$ and
$\boldsymbol\eta\in\mathbb R^L$ represent corrections
to the baseline-hazard and regression components,
respectively. We estimate $\boldsymbol\delta$ using
the target data alone through
\begin{equation}
\label{eq:optim_debias}
\widehat{\boldsymbol\delta}
=
\arg\min_{\boldsymbol\delta\in\mathbb R^{d_n}}
\left\{
L^{(0)}
\left(
\widehat{\boldsymbol\theta}^{\mathcal A}
+\boldsymbol\delta
\right)
+
\lambda_\zeta\|\boldsymbol\zeta\|_1
+
\lambda_\eta\|\boldsymbol\eta\|_1
\right\}.
\end{equation}
The resulting Cox-SieveTL estimator is
$\widehat{\boldsymbol\theta}
=
\widehat{\boldsymbol\theta}^{\mathcal A}
+\widehat{\boldsymbol\delta}
=
(\widehat{\boldsymbol\gamma}_n^\top,
\widehat{\boldsymbol\beta}^\top)^\top$.
Algorithm~1 summarizes the procedure, including estimation
of the target cumulative baseline hazard.

\begin{algorithm}[H]
\caption{Cox-SieveTL}
\label{alg:cox_sievetl}
\textbf{Input:}
Observations $\{O_i^{(k)}\}_{i=1}^{n_k}$ for
$k\in\{0\}\cup\mathcal A$, basis functions
$\{g_{j,n}\}_{j=1}^{p_n}$, and tuning parameters
$(\lambda_\zeta,\lambda_\eta)$.\\
\textbf{Output:}
$\widehat{\boldsymbol\beta}$ and $\widehat\Lambda_0$.
\begin{algorithmic}[1]
\STATE Obtain $\widehat{\boldsymbol\theta}^{\mathcal A}$
and $\widehat{\boldsymbol\delta}$ from
\eqref{eq:opt_transfer} and \eqref{eq:optim_debias}.
\STATE Set
$\widehat{\boldsymbol\theta}
=\widehat{\boldsymbol\theta}^{\mathcal A}
+\widehat{\boldsymbol\delta}$
and compute
$\widehat\Lambda_0(t)
=\int_0^t
\exp\{\widehat{\boldsymbol\gamma}_n^\top
\boldsymbol g_n(u)\}\,du$,
$t\in\widetilde{\mathcal T}$.
\end{algorithmic}
\end{algorithm}
Selection of the seive demention $p_n$ along with the regularization tuning parameters is disucussed in Section~\ref{sec:simulation}.
% For Theorem~\ref{thm:rate_transferring}, the nonnegative transfer level
% $h$ is bounded uniformly in $n$ and need not converge to zero.
% For Theorem~\ref{thm:os_normality}, we also permit bounded, nonvanishing $h$; the additional restrictions concern the target score, local curvature, sieve dimension and one-step remainder, rather than convergence of the transfer discrepancy to zero.

\subsection{Convergence Rates}
We now establish convergence rates for the Cox-SieveTL estimator
of the target regression coefficients and cumulative baseline
hazard, characterizing how the estimation accuracy depends on
the combined sample size, source--target heterogeneity, and
sieve approximation error.

Let $\boldsymbol\theta^{\mathcal A}
=(\boldsymbol\gamma_n^{\mathcal A\top},
\boldsymbol\beta^{\mathcal A\top})^\top$
denote the population counterpart of the pooled estimator
$\widehat{\boldsymbol\theta}^{\mathcal A}$, defined as
\[
\boldsymbol\theta^{\mathcal A}
=
\arg\min_{\boldsymbol\theta\in\mathbb R^{d_n}}
\mathbb E\{L_{\mathcal A}(\boldsymbol\theta)\}.
\]
The discrepancies between $\boldsymbol\theta^{\mathcal A}$
and the target parameter
$\boldsymbol\theta
=(\boldsymbol\gamma_n^\top,\boldsymbol\beta^\top)^\top$
provide a sieve-based measure of source--target heterogeneity,
which becomes more informative as the sieve approximation
error decreases. Specifically, define
\[
h_{\gamma,n}
=
\|\boldsymbol\gamma_n^{\mathcal A}
-\boldsymbol\gamma_n\|_1,
\qquad
h_\beta
=
\|\boldsymbol\beta^{\mathcal A}
-\boldsymbol\beta\|_1.
\]
The following theorem establishes the convergence rates of the
Cox-SieveTL estimator in terms of the combined sample size,
the pooled-to-target parameter discrepancies, and the sieve
approximation error. Its proof is provided in Supplementary
Section~\ref{sec:supp_theorem1_proof}.

\begin{thm}
\label{thm:rate_transferring}
Let \(\mathcal T=[0,\tau]\) be a fixed analysis interval, where
\(0<\tau <\tilde{\tau}\).
Suppose Assumptions~\ref{ASS:subgaussian}, \ref{ASS:p},
\ref{ass:omega_hessian} hold.
In the target-correction step of Algorithm~\ref{alg:cox_sievetl}, choose
\(
\lambda_\zeta\asymp\lambda_\eta
\asymp\sqrt{\frac{\log d_n}{n_0}},
\)
with fixed multiplicative constants.
Then the Cox-SieveTL estimator satisfies
\[
\left\|
\widehat{\boldsymbol\beta}-\boldsymbol\beta
\right\|_2
=
O_p\left(
N^{-1/2}
\right)
+
O_p\left\{\left(\frac{\log d_n}{n_0}\right)^{1/4}
(h_{\gamma,n}+h_\beta)^{1/2}
\right\},
\]
and
\[
\sup_{t\in\mathcal T}
\left|
\widehat\Lambda_0(t)-\Lambda_0(t)
\right|
=O_p\left[
N^{-1/2}
+
\left\{
\left(\frac{\log d_n}{n_0}\right)^{1/4}
(h_{\gamma,n}+h_\beta)^{1/2}
\wedge(h_{\gamma,n}+h_\beta)
\right\}
+p_n^{-\alpha}
\right].
\]
\end{thm}

%The regression rate includes the target-correction term\((\log d_n/n_0)^{1/4}(h_{\gamma,n}+h_\beta)^{1/2}\), without an additional pooled-population regression-bias term. The cumulative-hazard rate does not require orthogonality between the regression and baseline-hazard blocks.
\begin{remark}[Comparison with target-only estimation]
Existing transfer learning analyses, such as
\citet{li2024estimation} and \citet{tian2023transfer},
typically establish convergence rates for the full
parameter vector. In our growing-dimensional sieve setting,
a corresponding bound is
\[
\left\|
\boldsymbol D_n
(\widehat{\boldsymbol\theta}-\boldsymbol\theta)
\right\|_2
=
O_p\left\{
\sqrt{\frac{d_n\log d_n}{N}}
+m_{\eta,n}
\right\},
\]
where $D_n$ is defined in equation~\ref{eq:Dn} and $m_{\eta,n}$ is the target-correction term defined
in Supplementary Lemma~\ref{lem:full_parameter_localization}.
Such full-vector bounds do not directly yield the sharper
rates for the target regression coefficients and cumulative
baseline hazard in Theorem~\ref{thm:rate_transferring}.
To obtain these sharper rates, our proof exploits the semiparametric
structure of the Cox model. Specifically, we use
block-specific arguments to control the regression coefficients
and functional-specific arguments to control the cumulative
baseline hazard, together with refined score and curvature
bounds for the pooled estimator and target correction.
These arguments avoid the growing-dimensional factor in
the leading stochastic terms, yielding an $N^{-1/2}$
rate for both target quantities.

Compared with the typical $n_0^{-1/2}$ rate for target-only
estimation, a strictly faster convergence rate is obtained
when $n_{\mathcal A}/n_0\to\infty$ and the source--target
discrepancy and sieve-approximation terms are
$o(n_0^{-1/2})$. If these terms are $O(N^{-1/2})$,
the corresponding estimator achieves the pooled-sample
rate $O_p(N^{-1/2})$. Thus, the benefits of transfer
learning depend on sufficient source--target similarity,
as large discrepancies may offset the gains from
additional source observations.
\end{remark}

\section{Sieve-Based Transfer-Assisted Inference}
\label{sec:inference}

The Cox-SieveTL estimator developed in Section 2 borrows
information from source populations to improve estimation
accuracy while accounting for source--target heterogeneity.
However, the regularization used in the target correction
introduces shrinkage bias that may not be negligible relative
to sampling variability, making conventional inference
based directly on the penalized estimator unreliable.
To address this issue, we develop a transfer-assisted
one-step inference procedure, building on related approaches
for high-dimensional linear and generalized linear models
\citep{li2024estimation,tian2023transfer}.
Unlike these approaches, which rely on sparsity of
high-dimensional regression coefficients, our framework
involves growing-dimensional sieve coefficients without
sparsity assumptions. Moreover, our inferential targets
include not only regression coefficients but also cumulative
baseline hazards and conditional survival functions,
requiring additional control of sieve approximation and
nuisance estimation errors. 
%We establish asymptotic guarantees for the resulting one-step estimators and survival functionals.

\subsection{One-Step Estimators}
\label{sec:onestep}
We construct one-step estimators using influence functions
derived from the finite-dimensional sieve representation
of the Cox model.
Let $\boldsymbol U_n(O;\boldsymbol\theta)
=\nabla_{\boldsymbol\theta}
\ell^{(0)}(O;\boldsymbol\theta)$
denote the individual sieve log-likelihood score for the target
population, where the subscript $n$ reflects the growing
sieve dimension. Let
\[
\boldsymbol\Omega_{0,n}
=
\left\{
-\mathbb E_0\left[
\nabla_{\boldsymbol\theta}^2
\ell^{(0)}(O;\boldsymbol\theta)
\right]
\right\}^{-1}
\]
denote the inverse population negative sieve Hessian for the
target population, evaluated at the target sieve parameter
$\boldsymbol\theta$. Let
$\widehat{\boldsymbol\Omega}\in\mathbb R^{d_n\times d_n}$
denote its estimator, constructed in Section~3.2.
Partition the rows of $\widehat{\boldsymbol\Omega}$
conformably with
$\boldsymbol\theta
=(\boldsymbol\gamma_n^\top,\boldsymbol\beta^\top)^\top$,
and let
$\widehat{\boldsymbol\Omega}_{\gamma_n\cdot}$
and
$\widehat{\boldsymbol\Omega}_{\beta\cdot}$
denote the corresponding blocks of rows.

We construct one-step estimators by correcting the initial
Cox-SieveTL estimates using the target score and estimated
inverse-Hessian directions. Specifically, the one-step
estimators of the target regression coefficients and
cumulative baseline hazard are defined as
\begin{equation}
\widehat{\boldsymbol\beta}_{\mathrm{os}}
=
\widehat{\boldsymbol\beta}
+
\frac{1}{n_0}\sum_{i=1}^{n_0}
\widehat{\mathrm{IF}}_{\beta,n}(O_i),
\label{eq:beta_os_def}
\end{equation}
and
\begin{equation}
\widehat\Lambda_{0,\mathrm{os}}(t)
=
\widehat\Lambda_0(t)
+
\frac{1}{n_0}\sum_{i=1}^{n_0}
\widehat{\mathrm{IF}}_{\Lambda,n}(t;O_i),
\qquad t\in\mathcal T,
\label{eq:cumhaz_linearized_os}
\end{equation}
where, for $i=1,\ldots,n_0$, the estimated sieve influence functions are
\begin{equation}
\widehat{\mathrm{IF}}_{\beta,n}(O_i)
=
\widehat{\boldsymbol\Omega}_{\beta\cdot}
\boldsymbol U_n(O_i;\widehat{\boldsymbol\theta}),
\quad
\widehat{\mathrm{IF}}_{\Lambda,n}(t;O_i)
=
\widehat{\boldsymbol a}_t^\top
\widehat{\boldsymbol\Omega}_{\gamma_n\cdot}
\boldsymbol U_n(O_i;\widehat{\boldsymbol\theta}),
\label{eq:estimated_influence_functions}
\end{equation}
with
\begin{equation}
\widehat{\boldsymbol a}_t
=
\int_0^t
\boldsymbol g_n(u)\widehat\lambda_0(u)\,du,
\qquad
\widehat\lambda_0(u)
=
\exp\left\{
\widehat{\boldsymbol\gamma}_n^\top\boldsymbol g_n(u)
\right\}.
\label{eq:ahat_cumhaz}
\end{equation}

For a fixed time-independent covariate vector
$\boldsymbol x\in\mathbb R^L$, the target conditional
survival function is
\[
S(t\mid\boldsymbol x)
=
\exp\left\{-\Lambda_0(t)
\exp(\boldsymbol\beta^\top\boldsymbol x)\right\}.
\]
The corresponding one-step plug-in estimator is
\begin{equation}
\widehat S_{\mathrm{os}}(t\mid\boldsymbol x)
=
\exp\left\{
-\widehat\Lambda_{0,\mathrm{os}}(t)
\exp(\widehat{\boldsymbol\beta}_{\mathrm{os}}^\top
\boldsymbol x)
\right\}.
\label{eq:survival_os}
\end{equation}

\begin{comment}

We next extend the one-step procedure to the target
conditional survival function. For a fixed,
time-independent covariate vector
$\mathbf x\in\mathbb R^L$, the conditional survival
function under the Cox model is 
\[
S(t\mid\boldsymbol x)
=
\exp
\left[
-\Lambda_0(t)
\exp\{\boldsymbol\beta^\top\boldsymbol x\}
\right].
\]
Define its one-step plug-in estimator by
\begin{equation}
\widehat S_{\mathrm{os}}(t\mid\boldsymbol x)
=
\exp
\left[
-
\widehat\Lambda_{0,\mathrm{os}}(t)
\exp
\left\{
\widehat{\boldsymbol\beta}_{\mathrm{os}}^\top
\boldsymbol x
\right\}
\right].
\label{eq:survival_plugin_os}
\end{equation}
Therefore, define the influence function of the survival function below,
\[
\widehat{\mathrm{IF}}_{S,n}(t\mid\boldsymbol x;O_i)
=
-\widehat S_{\mathrm{os}}(t\mid\boldsymbol x)
e^{\widehat{\boldsymbol\beta}_{\mathrm{os}}^\top\boldsymbol x}
\left\{
\widehat{\mathrm{IF}}_{\Lambda,n}(t;O_i)
+
\widehat\Lambda_{0,\mathrm{os}}(t)
\boldsymbol x^\top\widehat{\mathrm{IF}}_{\beta,n}(O_i)
\right\}.
\]
% For compactness, write
% \(\widehat{\mathrm{IF}}_{S(\boldsymbol x),n}(t;O_i)
% =\widehat{\mathrm{IF}}_{S,n}(t\mid\boldsymbol x;O_i)\).
Under the finite-dimensional sieve approximation, we apply the chain
rule to obtain the estimated influence functions for the cumulative
baseline hazard and the conditional survival function.
Equations~\eqref{eq:IF_beta_lambda_supp} and~\eqref{eq:IF_survival_supp}
in the Supplementary Material give the corresponding population
influence functions.
\end{comment}

\subsection{Inverse-Hessian Estimation}
\label{eq:empirical_hessians}
Estimating the inverse Hessian from target data alone can be
unstable when the target sample is small relative to the growing
sieve dimension. Motivated by transfer-assisted inference methods
for high-dimensional regression \citep{li2024estimation,tian2023transfer},
we estimate the target inverse Hessian $\boldsymbol\Omega_{0,n}$
through three steps: (i) standardizing the empirical Hessians
to account for different parameter scales, (ii) estimating
inverse-Hessian directions using pooled data followed by
regularized target-specific corrections to accommodate
source--target heterogeneity, and (iii) transforming the
resulting estimator back to the original parameter scale.

Let
$H_0(\boldsymbol\theta)
=\nabla_{\boldsymbol\theta}^2
L^{(0)}(\boldsymbol\theta)$
and
$H_{\mathcal A}(\boldsymbol\theta)
=\nabla_{\boldsymbol\theta}^2
L_{\mathcal A}(\boldsymbol\theta)$
denote the empirical Hessians of the target and pooled
negative log-likelihoods, respectively. Define
%\begin{equation}
$\widehat{\boldsymbol H}_0
=H_0(\widehat{\boldsymbol\theta})
$ and 
$
\widehat{\boldsymbol H}_{\mathcal A}
=H_{\mathcal A}
(\widehat{\boldsymbol\theta}^{\mathcal A}).
$
%\end{equation}

\noindent\textit{Step 1: Hessian standardization.}
The growing-dimensional sieve representation introduces
different Hessian scales for the baseline-hazard and
regression components. Specifically, the local support
of B-spline basis functions implies that the diagonal
entries of the spline-block Hessian are typically of
order $p_n^{-1}$, whereas those of the regression block
are of constant order. To account for this difference,
we introduce the scaling matrix
\begin{equation}
\label{eq:Dn}
\boldsymbol D_n
=
\operatorname{diag}(p_n^{-1/2}I_{p_n},I_L)
\end{equation}
and define the standardized empirical Hessians
$
\widehat{\widetilde{\boldsymbol H}}_0
=
\boldsymbol D_n^{-1}
\widehat{\boldsymbol H}_0
\boldsymbol D_n^{-1}$,
and 
$\widehat{\widetilde{\boldsymbol H}}_{\mathcal A}
=
\boldsymbol D_n^{-1}
\widehat{\boldsymbol H}_{\mathcal A}
\boldsymbol D_n^{-1}.
$
This scaling places the spline and regression
components on comparable scales without altering
the original Cox-SieveTL estimator.

\noindent\textit{Step 2: Transfer-assisted inverse-Hessian
estimation.}
For $j=1,\ldots,d_n$, let $\boldsymbol e_j$ denote
the $j$th canonical basis vector in $\mathbb R^{d_n}$.
We first estimate the $j$th inverse-Hessian direction
using the standardized pooled Hessian:
\begin{equation}
\widehat{\widetilde{\boldsymbol\omega}}_j^{\mathcal A}
=
\arg\min_{\boldsymbol\omega\in\mathbb R^{d_n}}
\frac{1}{2}
\left\|
\widehat{\widetilde{\boldsymbol H}}_{\mathcal A}
\boldsymbol\omega-\boldsymbol e_j
\right\|_2^2.
\label{eq:pooled_inverse_direction}
\end{equation}
To account for source--target heterogeneity,
we then estimate a target-specific correction
\begin{equation}
\widehat{\widetilde{\boldsymbol\delta}}_j
=
\arg\min_{\boldsymbol\delta\in\mathbb R^{d_n}}
\left\{
\frac{1}{2}
\left\|
\widehat{\widetilde{\boldsymbol H}}_0
\left(
\widehat{\widetilde{\boldsymbol\omega}}_j^{\mathcal A}
+\boldsymbol\delta
\right)
-\boldsymbol e_j
\right\|_2^2
+
\lambda_j\|\boldsymbol\delta\|_1
\right\},
\label{eq:target_inverse_correction}
\end{equation}
where $\lambda_j>0$ controls the target-specific
correction. For the theoretical results, we choose
$\lambda_j\asymp\sqrt{\log d_n/n_0}$ uniformly over
$j=1,\ldots,d_n$, with the multiplicative constants
specified in Supplementary Lemma~\ref{lem:Omega_col_rate}.
In implementation, $\lambda_j$ is selected using
the data-driven criterion described in Section~4.

Combining the pooled directions with their
target-specific corrections gives
\[
\widehat{\widetilde{\boldsymbol\omega}}_j
=
\widehat{\widetilde{\boldsymbol\omega}}_j^{\mathcal A}
+
\widehat{\widetilde{\boldsymbol\delta}}_j,
\qquad j=1,\ldots,d_n.
\]

\noindent\textit{Step 3: Transformation to the original scale.}
Let
\[
\widehat{\widetilde{\boldsymbol\Omega}}
=
\left(
\widehat{\widetilde{\boldsymbol\omega}}_1,
\ldots,
\widehat{\widetilde{\boldsymbol\omega}}_{d_n}
\right)^\top.
\]
The final estimator of the target inverse Hessian,
transformed back to the original parameter scale, is defined as
\begin{equation}
\widehat{\boldsymbol\Omega}
=
\boldsymbol D_n^{-1}
\widehat{\widetilde{\boldsymbol\Omega}}
\boldsymbol D_n^{-1}.
\label{eq:inverse_hessian_estimator}
\end{equation}

\subsection{Asymptotic Theory and Inference}

The following theorem establishes asymptotic normality for the
target regression coefficients and functional weak convergence
for the cumulative baseline hazard and conditional survival
function in $\ell^\infty(\mathcal T)$, the space of bounded
real-valued functions on $\mathcal T$ equipped with the
supremum norm. Here, $\rightsquigarrow$ denotes weak
convergence and $\|\cdot\|_{\mathrm{op}}$ denotes the
operator norm. The proof is provided in Supplementary
Section~\ref{sec:supp_theorem2_proof}.
% We write
% \(\boldsymbol\theta_n=(\boldsymbol\gamma_n^\top,\boldsymbol\beta^\top)^\top\)
% for the target sieve approximation anchor in Section~\ref{sec:estimation}.
% The localization, inverse-Hessian, and remainder rates are defined in
% Supplementary Lemma~\ref{lem:os_rate_consequences}, equation~\eqref{eq:q_beta_lambda_os_supp}. Their small-order conditions,
% including
% \(\sqrt{n_0}q_{\beta,\mathrm{os}}=o(1)\) and
% \(\sqrt{n_0}q_{\Lambda,\mathrm{os}}=o(1)\),
% follow by
% Lemma~\ref{lem:os_rate_consequences}.

% Supplementary Lemma~\ref{lem:Omega_col_rate} bounds the inverse-Hessian
% estimator \(\widehat{\widetilde{\boldsymbol\Omega}}\). Lemma~\ref{lem:os_linear_representation}
% gives the linear representations. 

% \begin{remark}
% \label{rem:inference_proof_scope}
% The additional one-step rate requirements are collected in
% Assumption~\ref{ass:os_rates}. Under the fixed target data-generating
% law, Supplementary Lemmas~\ref{lem:B_information_identity_primitive}
% and~\ref{lem:B_covariance_limits_primitive} establish the three
% population covariance limits. Supplementary
% Lemma~\ref{lem:B_direct_projection_tightness} establishes functional
% tightness. No separate covariance-limit or tightness assumption is needed.
% \end{remark}

\begin{thm}
\label{thm:os_normality}
Suppose Assumptions A.1--A.4 hold.  Then the following results hold: 

\begin{enumerate}
\item[(a)] For the target regression coefficients,
\begin{equation}
\sqrt{n_0}
(\widehat{\boldsymbol\beta}_{\mathrm{os}}
-\boldsymbol\beta)
\xrightarrow{d}
N_L(\boldsymbol 0_L,\boldsymbol V_\beta),
\label{eq:beta_os_clt}
\end{equation}
where $\boldsymbol V_\beta$ is the limiting covariance
matrix defined in the proof of Supplementary Lemma~\ref{lem:Omega_col_rate}.

\item[(b)] For the target cumulative baseline hazard,
\begin{equation}
\sqrt{n_0}
\{\widehat\Lambda_{0,\mathrm{os}}(\cdot)
-\Lambda_0(\cdot)\}
\rightsquigarrow
\mathbb G_\Lambda(\cdot)
\quad\text{in }\ell^\infty(\mathcal T),
\label{eq:cumhaz_os_clt}
\end{equation}
where $\mathbb G_\Lambda$ is a tight mean-zero Gaussian
process with covariance kernel
$K_\Lambda(s,t)$, defined in the proof of Supplementary
Lemma~\ref{lem:Omega_col_rate}.
Its pointwise variance is
$V_\Lambda(t)=K_\Lambda(t,t)$.

\item[(c)] For the target conditional survival function
at any fixed time-independent covariate vector
$\boldsymbol x\in\mathbb R^L$,
\begin{equation}
\sqrt{n_0}
\{\widehat S_{\mathrm{os}}(\cdot\mid\boldsymbol x)
-S(\cdot\mid\boldsymbol x)\}
\rightsquigarrow
\mathbb G_S(\cdot\mid\boldsymbol x)
\quad\text{in }\ell^\infty(\mathcal T),
\label{eq:survival_os_clt}
\end{equation}
where $\mathbb G_S(\cdot\mid\boldsymbol x)$ is a tight
mean-zero Gaussian process with covariance kernel
$K_S(s,t\mid\boldsymbol x)$, derived in Supplementary
Section~\ref{sec:supp_theorem2_proof}. Its pointwise variance is
$V_S(t\mid\boldsymbol x)=K_S(t,t\mid\boldsymbol x)$.
\end{enumerate}
\end{thm}

\paragraph*{Variance Estimation.}
Let $\widehat{\boldsymbol\Omega}_{\gamma_n\gamma_n}$
and $\widehat{\boldsymbol\Omega}_{\beta\beta}$
denote the diagonal blocks of the estimated inverse Hessian
$\widehat{\boldsymbol\Omega}$ corresponding to
$\boldsymbol\gamma_n$ and $\boldsymbol\beta$, respectively.

For the regression coefficients, we estimate the asymptotic
covariance matrix $\boldsymbol V_\beta$ by
$\widehat{\boldsymbol\Omega}_{\beta\beta}$.

For the cumulative baseline hazard, define
\begin{equation}
\widehat V_\Lambda(t)
=
\widehat{\boldsymbol a}_t^\top
\widehat{\boldsymbol\Omega}_{\gamma_n\gamma_n}
\widehat{\boldsymbol a}_t
\end{equation}

For the conditional survival function at a fixed covariate vector
\(\boldsymbol x\in\mathbb R^L\), let
\(\widehat S(t\mid\boldsymbol x)
=
\exp[-\widehat\Lambda_0(t)
\exp\{\widehat{\boldsymbol\beta}^{\top}\boldsymbol x\}]\)
and
\(\widehat{\boldsymbol c}_t(\boldsymbol x)
=
(\widehat{\boldsymbol a}_t^\top,
\widehat\Lambda_0(t)\boldsymbol x^\top)^\top\).
Define
\begin{equation}
\widehat V_S(t\mid\boldsymbol x)
=
\widehat S(t\mid\boldsymbol x)^2
\exp
\left\{
2\widehat{\boldsymbol\beta}^{\top}\boldsymbol x
\right\}
\widehat{\boldsymbol c}_t(\boldsymbol x)^\top
\widehat{\boldsymbol\Omega}
\widehat{\boldsymbol c}_t(\boldsymbol x).
\label{eq:var_survival_hat}
\end{equation}

The following proposition establishes consistency of the
proposed variance estimators under bounded source--target
heterogeneity and a growing sieve dimension. Its proof is
provided in Supplementary
Section~\ref{sec:supp_variance_consistency_proof}.
\begin{prop}[Variance consistency]
\label{lem:variance_consistency}
Suppose Assumptions~\ref{ASS:subgaussian}, \ref{ASS:p},
\ref{ass:omega_hessian}, and~\ref{ass:os_rates} hold.
Then, for any fixed \(\boldsymbol x\in\mathbb R^L\),
\[
\begin{aligned}
\left\|\widehat{\boldsymbol\Omega}_{\beta\beta}
-\boldsymbol V_\beta\right\|_{\mathrm{op}} &= o_p(1),\\
\sup_{t\in\mathcal T}
\left|\widehat V_\Lambda(t)-V_\Lambda(t)\right| &= o_p(1),\\
\sup_{t\in\mathcal T}
\left|\widehat V_S(t\mid\boldsymbol x)-V_S(t\mid\boldsymbol x)\right|
&= o_p(1).
\end{aligned}
\]
\end{prop}

\noindent\textit{Pointwise Inference.}
Theorem~2 and Proposition~1 justify Wald-type inference for the target regression coefficients, cumulative
baseline hazard, and conditional survival probabilities.
For example, for $j=1,\ldots,L$, an asymptotic
$(1-\alpha)$ confidence interval for $\beta_j$ is
\[
\widehat\beta_{\mathrm{os},j}
\pm z_{1-\alpha/2}
\left\{
\frac{\widehat{\boldsymbol\Omega}_{\beta\beta,jj}}
{n_0}
\right\}^{1/2},
\]
where $z_{1-\alpha/2}$ is the $(1-\alpha/2)$ quantile
of the standard normal distribution.

Similarly, for a fixed $t$, 
$(1-\alpha)$ confidence intervals for
$\Lambda_0(t)$ and $S(t\mid\boldsymbol x)$ are
\[ 
\widehat\Lambda_{0,\mathrm{os}}(t)
\pm z_{1-\alpha/2}
\left\{\frac{\widehat V_\Lambda(t)}{n_0}\right\}^{1/2}
\quad 
\mbox{and}
\quad
\widehat S_{\mathrm{os}}(t\mid\boldsymbol x)
\pm z_{1-\alpha/2}
\left\{
\frac{\widehat V_S(t\mid\boldsymbol x)}{n_0}
\right\}^{1/2},
\]
respectively.

\noindent\textit{Simultaneous Confidence Bands.}
Following the equal-precision confidence band approach
in survival analysis, we construct studentized simultaneous
confidence bands for the target cumulative baseline hazard
and conditional survival function over a fixed interval
$[t_L,t_U]\subset(0,\tau]$, where $0<t_L<t_U\leq\tau$ are fixed endpoints such that
the asymptotic variances $V_\Lambda(t)$ and
$V_S(t\mid\boldsymbol x)$ are bounded away from zero
on $[t_L,t_U]$.

For $q\in\{\Lambda,S(\boldsymbol x)\}$, let
$\widehat{\mathrm{IF}}_{q,n}(t;O_i)$ denote the
corresponding estimated sieve influence function,
where $\widehat{\mathrm{IF}}_{\Lambda,n}(t;O_i)$
is defined in \eqref{eq:estimated_influence_functions}
and $\widehat{\mathrm{IF}}_{S,n}(t\mid\boldsymbol x;O_i)$
is obtained by the delta method as
\begin{equation}
\begin{aligned}
\widehat{\mathrm{IF}}_{S,n}(t\mid\boldsymbol x;O_i)
={}&-\widehat S(t\mid\boldsymbol x)
\exp\{\widehat{\boldsymbol\beta}^{\top}\boldsymbol x\}\\
&\times\left\{
\widehat{\mathrm{IF}}_{\Lambda,n}(t;O_i)
+\widehat\Lambda_0(t)\,
\boldsymbol x^\top\widehat{\mathrm{IF}}_{\beta,n}(O_i)
\right\}.
\end{aligned}
\label{eq:IF_survival}
\end{equation}
Define the Gaussian multiplier process
$
\widehat Z_{q,n}^*(t)
=
n_0^{-1/2}\sum_{i=1}^{n_0}
\xi_i\widehat{\mathrm{IF}}_{q,n}(t;O_i),
\qquad t\in[t_L,t_U],
$
where $\xi_i\overset{\mathrm{i.i.d.}}{\sim}N(0,1)$,
independently of the data.
Let $\widehat c_{q,1-\alpha}$ be the conditional
$(1-\alpha)$ quantile of
\(
\sup_{t\in[t_L,t_U]}
\frac{|\widehat Z_{q,n}^*(t)|}
{\widehat V_q(t)^{1/2}},
\)
where $\widehat V_q=\widehat V_\Lambda$ for $q=\Lambda$
and $\widehat V_q=\widehat V_S(\cdot\mid\boldsymbol x)$
for $q=S(\boldsymbol x)$.

The resulting $(1-\alpha)$ studentized simultaneous
confidence band is
\begin{equation}
\widehat\Psi_{q,n}(t)
\pm
\widehat c_{q,1-\alpha}
\left\{\frac{\widehat V_q(t)}{n_0}\right\}^{1/2},
\qquad t\in[t_L,t_U],
\label{eq:simultaneous_band}
\end{equation}
where
$\widehat\Psi_{\Lambda,n}
=\widehat\Lambda_{0,\mathrm{os}}$
and
$\widehat\Psi_{S(\boldsymbol x),n}
=\widehat S_{\mathrm{os}}(\cdot\mid\boldsymbol x)$.

Under the conditions of Theorem~2 and Proposition~1,
Supplementary Lemma~\ref{lem:conditional_multiplier_validity} establishes conditional weak
convergence of the studentized multiplier process and
asymptotic simultaneous coverage of $1-\alpha$.

\section{Simulation}
\label{sec:simulation}

In this section, we conduct simulation studies to evaluate the estimation accuracy and inferential performance of Cox-SieveTL under varying degrees of source–target heterogeneity and target sample sizes in comparison with some other competing methods.

\paragraph*{Simulation setup.}
We consider four source--target configurations: identical populations,
covariate shift, regression coefficient shift, and baseline-hazard shift.
The source sample size is fixed at $n_{\mathcal A}=600$, and the target
sample size varies over $n_0\in\{50,200\}$. Estimation and pointwise inference results are based on
1,000 Monte Carlo replications.

In the target population, covariates are independently generated as
$x_{i1},x_{i3},x_{i4},x_{i5}\sim\mathrm{Unif}[0,1]$ and
$x_{i2}\sim\mathrm{Bernoulli}(0.5)$, with regression coefficient
$\boldsymbol\beta=(-0.5,0.5,0.2,0.1,0.1)^\top$.
Event times follow a Weibull distribution with shape parameter $2$
and scale parameter
$\exp(-\boldsymbol x_i^\top\boldsymbol\beta/2)$,
corresponding to the baseline hazard $\lambda_0(t)=2t$.

The source population follows the same data-generating mechanism
as the target, except for the following modifications:
(i) Setting~1: no modification;
(ii) Setting~2: $x_{i3}\sim\mathrm{Beta}(1,2)$;
(iii) Setting~3:
$\boldsymbol\beta^{(S)}=(-0.5,0.4,0.2,0.1,0.1)^\top$;
and (iv) Setting~4: the source baseline hazard is
$\lambda_0^{(S)}(t)=2.5t$.

Independent censoring times follow $C\sim\mathrm{Exp}(1/c_1)$.
We report results for $c_1=4$ (approximately $17.8\%$ target
censoring), with additional results for $c_1=1$ (approximately
$51.4\%$ target censoring) in
Sections~\ref{sec:add_estimation} and~\ref{sec:add_inference}
of the Supplementary Material.

%\subsection{Simulation Setup}
%\label{sec:setup}

\noindent\textbf{Sieve implementation and tuning parameter selection.}
For Cox-SieveTL, we approximate the log-baseline hazards using
cubic B-splines with knots determined by the pooled observed event
times. Following \citet{li2016fitting,zhang2009adaptive}, we set
$\hat p_n=\lfloor cM^{1/3}\rfloor+4$, where $M$ is the number of
distinct pooled event times and $c>0$ is a tuning constant.
Interior knots are placed at equally spaced quantiles of the
pooled observed event times, with boundary knots
at the minimum and maximum observed event times.

For estimation, we follow Algorithm~\ref{alg:cox_sievetl} and set
$\lambda_\zeta=c_\zeta\sqrt{\log d/n_0}$ and
$\lambda_\eta=c_\eta\sqrt{\log d/n_0}$.
The sieve dimension and penalty parameters are jointly selected
by minimizing the target-based Bayesian information type criterion
\begin{equation}
\label{eq:bic_estimation}
\begin{aligned}
\mathrm{BIC}(\hat p_n,\lambda_\zeta,\lambda_\eta)
={}
L^{(0)}
\left\{
\widehat{\boldsymbol\theta}
(\hat p_n,\lambda_\zeta,\lambda_\eta)
\right\} %\\
+
\frac{\log n_0}{n_0}
\left(
\left\|\widehat{\boldsymbol\zeta}
(\hat p_n,\lambda_\zeta,\lambda_\eta)\right\|_0
+
\left\|\widehat{\boldsymbol\eta}
(\hat p_n,\lambda_\zeta,\lambda_\eta)\right\|_0
\right).
\end{aligned}
\end{equation}
where $L^{(0)}$ is the target negative full log-likelihood
defined in \eqref{eq:loss_population}, and $\|\cdot\|_0$
counts the nonzero components.

For one-step inference, we set the regularization parameter
for the $j$th inverse-Hessian column to
$\lambda_j(c_2)=c_2\sqrt{\log d/n_0}$ and select $c_2$
by minimizing the BIC-type criterion
\begin{equation}
\label{eq:bic_inverse_hessian}
\begin{aligned}
\mathrm{BIC}_{\Omega,j}(c_2)
={}
\frac{1}{2}
\left\|
\widehat{\widetilde{\boldsymbol H}}_0
\widehat{\widetilde{\boldsymbol\omega}}_j(c_2)
-\boldsymbol e_j
\right\|_2^2
+
\frac{\log n_0}{n_0}
\left\|
\widehat{\widetilde{\boldsymbol\delta}}_j(c_2)
\right\|_0.
\end{aligned}
\end{equation}
where
$\widehat{\widetilde{\boldsymbol\omega}}_j(c_2)
=
\widehat{\widetilde{\boldsymbol\omega}}_j^{\mathcal A}
+
\widehat{\widetilde{\boldsymbol\delta}}_j(c_2)$.

\noindent\textbf{Estimation performance.}
We compare Cox-SieveTL with four competing methods:
\textit{Coxph(Target)}, fitted to target data only;
\textit{Coxph(Combined)}, fitted to pooled source and target data;
\textit{TransCox}~\citep{li2023accommodating}; and
\textit{CoxKL}~\citep{wang2023incorporating}.
The transfer learning benchmarks use the authors' reference
implementations and recommended tuning procedures.
For the benchmark methods, the target cumulative baseline hazard is
estimated using a Breslow-type estimator; \textit{TransCox}
additionally transfers baseline-hazard increments at observed
target event times, whereas \textit{CoxKL} transfers only
regression information.

\begin{figure}[!htbp]
\centering
\includegraphics[width=0.9\textwidth]
{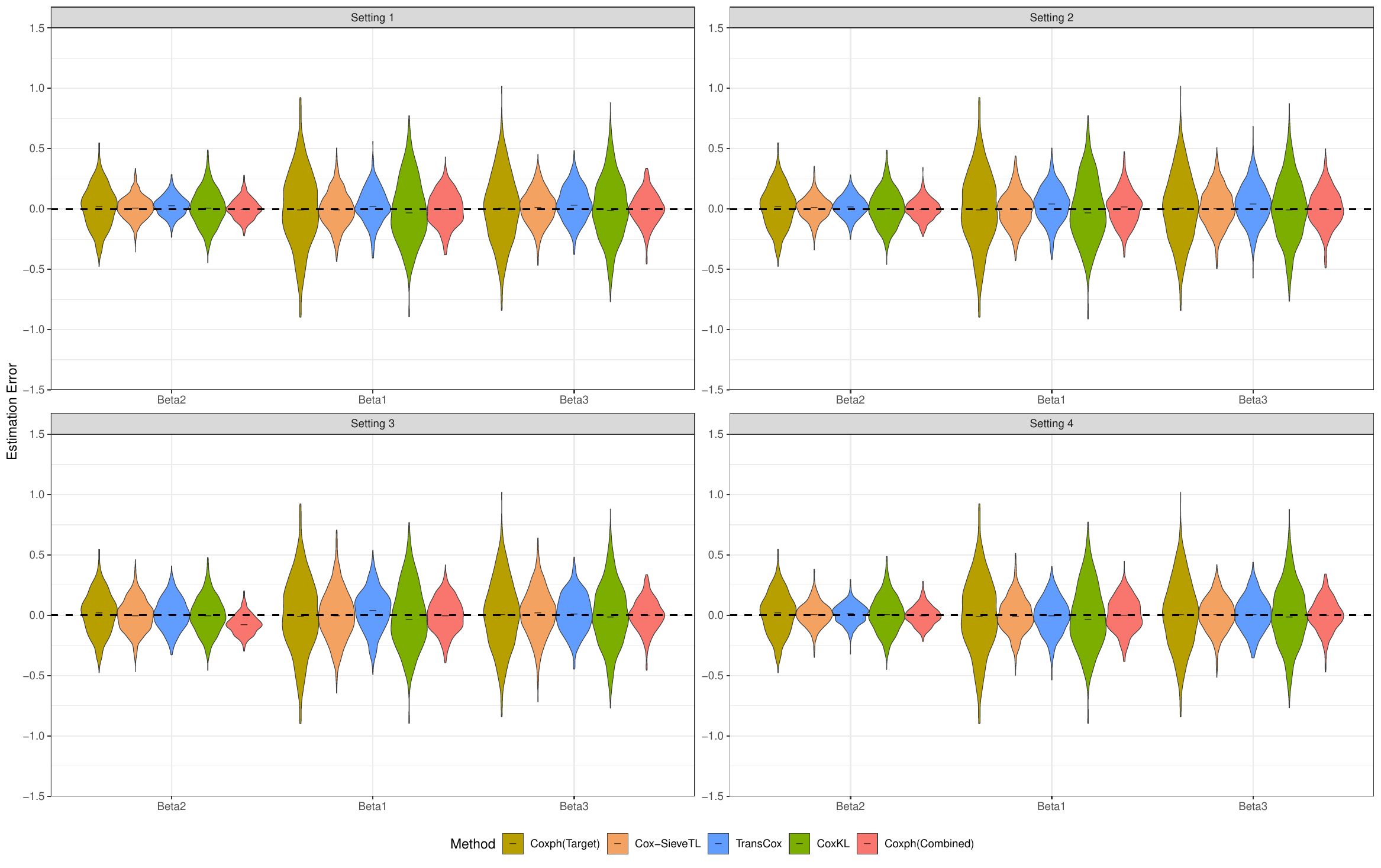}
\caption{Distributions of estimation errors
($\widehat{\beta}_j-\beta_j$, $j=1,2,3$)
for the target regression coefficients under
Settings~1--4 with $(n_0,n_{\mathcal A})=(200,600)$
and $c_1=4$.}
\label{fig:beta_bias_main_c4}
\end{figure}

\begin{figure}[!htbp]
\centering
\includegraphics[width=0.9\textwidth]
{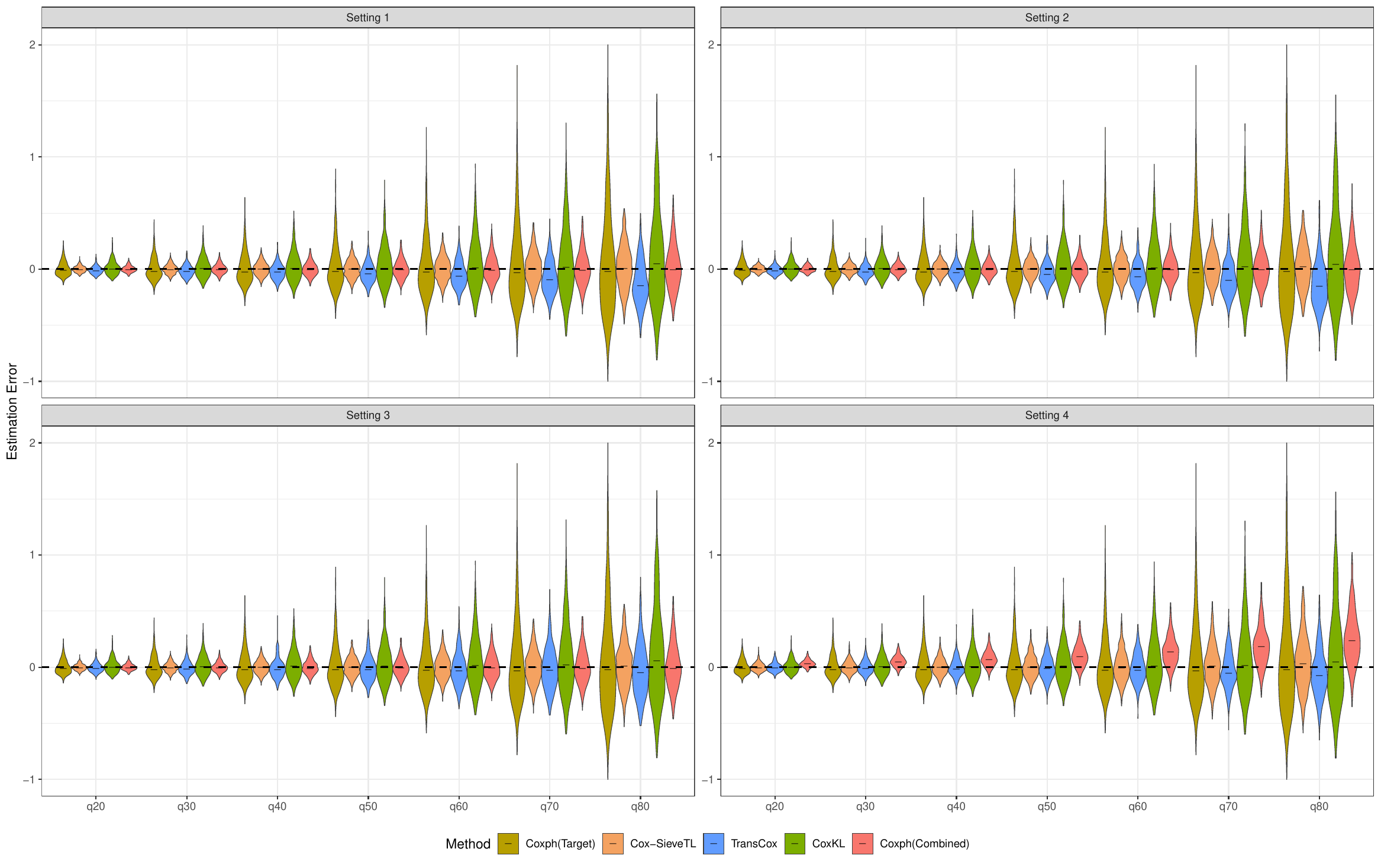}
\caption{Distributions of estimation errors
($\widehat{\Lambda}_0(t)-\Lambda_0(t)$)
for the target cumulative baseline hazard at selected
quantiles of observed target event times under
Settings~1--4 with $(n_0,n_{\mathcal A})=(200,600)$
and $c_1=4$.}
\label{fig:cumh_bias_main_c4}
\end{figure}

Figures~\ref{fig:beta_bias_main_c4} and
\ref{fig:cumh_bias_main_c4} compare estimation biases
for the target regression coefficients and cumulative
baseline hazard, respectively, under Settings~1--4
with $(n_0,n_{\mathcal A})=(200,600)$ and $c_1=4$.
Additional results for smaller target samples and heavier
censoring are provided in Section~\ref{sec:add_estimation}
of the Supplementary Material.

For regression coefficients, Cox-SieveTL exhibits substantially
more concentrated estimation-error distributions than
\textit{Coxph(Target)} and \textit{CoxKL} across all four
settings, with small biases and performance comparable to
\textit{TransCox}. Under coefficient shift (Setting~3),
the error distribution of \textit{Coxph(Combined)} shifts
downward for the affected coefficient, whereas that of
Cox-SieveTL remains centered near zero. Overall, Cox-SieveTL
achieves greater estimation precision than \textit{Coxph(Target)}
and \textit{CoxKL}, comparable performance to \textit{TransCox},
and greater robustness to coefficient heterogeneity than
\textit{Coxph(Combined)}.

For cumulative baseline hazards, estimation-error distributions
become increasingly dispersed at later event-time quantiles.
Cox-SieveTL exhibits substantially more concentrated error
distributions than \textit{Coxph(Target)} and \textit{CoxKL}
across all four settings, with particularly pronounced gains
at later quantiles. Notably, \textit{TransCox} exhibits
substantial negative bias in the upper tail of the follow-up
period under some settings, whereas Cox-SieveTL remains
more closely centered around zero. Under baseline-hazard
shift (Setting~4), \textit{Coxph(Combined)} exhibits an
increasing positive shift in estimation errors, while
Cox-SieveTL remains closer to zero. Overall, Cox-SieveTL
achieves greater estimation precision than
\textit{Coxph(Target)} and \textit{CoxKL}, substantially
smaller late-time bias than \textit{TransCox} in some
settings, and greater robustness to baseline-hazard
heterogeneity than \textit{Coxph(Combined)}.

\medskip
\noindent\textbf{Inferential performance.}
We compare the proposed one-step inference procedure with
\textit{Coxph(Target)}, a natural benchmark for valid
target-specific inference. Naive pooling through
\textit{Coxph(Combined)} may introduce bias under
source--target heterogeneity, while \textit{TransCox}
relies on bootstrap inference without established
asymptotic validity \citep{li2023accommodating}.
Moreover, \textit{CoxKL} does not provide inference
for cumulative baseline hazards \citep{wang2023incorporating}.

% Table~\ref{tab:sim_beta_os_c4} reports empirical and estimated
% standard errors and coverage probabilities of nominal 95\%
% confidence intervals for the target regression coefficients
% under Settings~1--4. Compared with \textit{Coxph(Target)},
% the proposed one-step procedure achieves smaller empirical
% standard errors in nearly all configurations, with substantial
% reductions of approximately 19--30\% for $n_0=50$ under
% Setting~1. The estimated standard errors generally agree
% with the empirical variability, and coverage probabilities
% remain close to the nominal level. Some overcoverage occurs
% under coefficient shift (Setting~3), while modest undercoverage
% appears under baseline-hazard shift (Setting~4), particularly
% for smaller target samples.

Table~\ref{tab:sim_beta_os_c4} reports empirical standard
errors, estimated standard errors, and coverage probabilities
of nominal 95\% confidence intervals for the target regression
coefficients under Settings~1--4, with
$n_0\in\{50, 200\}$ and $n_{\mathcal A}=600$.
Compared with \textit{Coxph(Target)}, the proposed one-step
procedure generally achieves smaller empirical standard
errors, with more pronounced gains for smaller target
samples. For example, under Setting~1 with $n_0=50$, Cox-SieveTL reduced the empirical standard
error for $\widehat{\beta}_1$ by about 23\% relative to Coxph(Target) (0.54 versus 0.70).
The estimated standard errors closely track
the empirical variability, and coverage probabilities
are generally near the nominal level, with modest
departures under coefficient and baseline-hazard shifts. For example, under Setting 1 with $n_0 = 50$, the coverage probability for $\beta_4$ increases from 91\% for Coxph(Target) to 95\% for Cox-SieveTL.

% Retain the existing inference tables here.

\begin{table}[!htbp]
\centering
\caption{Inference for target regression coefficients under Settings~1--4
($c_1=4$): empirical standard errors (EmpSE), median estimated standard errors (MedSE), and empirical coverage
(CP) of nominal 95\% Wald confidence intervals. Entries correspond to
$n_0=50$ and $n_0=200$, with $n_{\mathcal A}=600$ for Cox-SieveTL.
Target-only results are identical across settings; Monte Carlo biases
are omitted because they are small relative to EmpSE.}
\label{tab:sim_beta_os_c4}
\begingroup
\scriptsize
\setlength{\tabcolsep}{2.5pt}
\renewcommand{\arraystretch}{0.84}
\resizebox{\textwidth}{!}{%
\begin{tabular}{@{}llcccccc|cccccc@{}}
\toprule
& & \multicolumn{6}{c|}{$n_0=50$} & \multicolumn{6}{c}{$n_0=200$} \\
\cmidrule(lr){3-8}\cmidrule(lr){9-14}
& & \multicolumn{3}{c}{Cox-SieveTL} & \multicolumn{3}{c|}{\textit{Coxph(Target)}}
  & \multicolumn{3}{c}{Cox-SieveTL} & \multicolumn{3}{c}{\textit{Coxph(Target)}} \\
\cmidrule(lr){3-5}\cmidrule(lr){6-8}\cmidrule(lr){9-11}\cmidrule(lr){12-14}
Setting & Parameter & EmpSE & MedSE & CP & EmpSE & MedSE & CP & EmpSE & MedSE & CP & EmpSE & MedSE & CP \\
\midrule
\multirow{5}{*}{1} & $\beta_{1}$ & 0.54 & 0.54 & 0.95 & 0.70 & 0.64 & 0.93 & 0.28 & 0.28 & 0.95 & 0.30 & 0.28 & 0.94 \\
 & $\beta_{2}$ & 0.33 & 0.32 & 0.94 & 0.41 & 0.36 & 0.93 & 0.16 & 0.16 & 0.95 & 0.17 & 0.17 & 0.94 \\
 & $\beta_{3}$ & 0.53 & 0.54 & 0.96 & 0.72 & 0.63 & 0.93 & 0.26 & 0.27 & 0.97 & 0.28 & 0.28 & 0.96 \\
 & $\beta_{4}$ & 0.53 & 0.54 & 0.95 & 0.75 & 0.62 & 0.91 & 0.28 & 0.27 & 0.95 & 0.30 & 0.28 & 0.94 \\
 & $\beta_{5}$ & 0.53 & 0.54 & 0.95 & 0.71 & 0.62 & 0.93 & 0.28 & 0.27 & 0.94 & 0.30 & 0.28 & 0.94 \\
\midrule
\multirow{5}{*}{2} & $\beta_{1}$ & 0.54 & 0.54 & 0.95 & 0.70 & 0.64 & 0.93 & 0.27 & 0.28 & 0.95 & 0.30 & 0.28 & 0.94 \\
 & $\beta_{2}$ & 0.33 & 0.32 & 0.95 & 0.41 & 0.36 & 0.93 & 0.16 & 0.16 & 0.95 & 0.17 & 0.17 & 0.94 \\
 & $\beta_{3}$ & 0.57 & 0.57 & 0.96 & 0.72 & 0.63 & 0.93 & 0.27 & 0.28 & 0.96 & 0.28 & 0.28 & 0.96 \\
 & $\beta_{4}$ & 0.53 & 0.54 & 0.95 & 0.75 & 0.62 & 0.91 & 0.28 & 0.27 & 0.95 & 0.30 & 0.28 & 0.94 \\
 & $\beta_{5}$ & 0.53 & 0.54 & 0.96 & 0.71 & 0.62 & 0.93 & 0.28 & 0.27 & 0.94 & 0.30 & 0.28 & 0.94 \\
\midrule
\multirow{5}{*}{3} & $\beta_{1}$ & 0.58 & 0.63 & 0.97 & 0.70 & 0.64 & 0.93 & 0.28 & 0.28 & 0.95 & 0.30 & 0.28 & 0.94 \\
 & $\beta_{2}$ & 0.35 & 0.36 & 0.96 & 0.41 & 0.36 & 0.93 & 0.16 & 0.17 & 0.96 & 0.17 & 0.17 & 0.94 \\
 & $\beta_{3}$ & 0.56 & 0.62 & 0.98 & 0.72 & 0.63 & 0.93 & 0.26 & 0.28 & 0.97 & 0.28 & 0.28 & 0.96 \\
 & $\beta_{4}$ & 0.56 & 0.61 & 0.97 & 0.75 & 0.62 & 0.91 & 0.28 & 0.28 & 0.96 & 0.30 & 0.28 & 0.94 \\
 & $\beta_{5}$ & 0.55 & 0.62 & 0.97 & 0.71 & 0.62 & 0.93 & 0.28 & 0.28 & 0.95 & 0.30 & 0.28 & 0.94 \\
\midrule
\multirow{5}{*}{4} & $\beta_{1}$ & 0.54 & 0.56 & 0.95 & 0.70 & 0.64 & 0.93 & 0.30 & 0.29 & 0.94 & 0.30 & 0.28 & 0.94 \\
 & $\beta_{2}$ & 0.34 & 0.33 & 0.93 & 0.41 & 0.36 & 0.93 & 0.17 & 0.17 & 0.96 & 0.17 & 0.17 & 0.94 \\
 & $\beta_{3}$ & 0.54 & 0.55 & 0.94 & 0.72 & 0.63 & 0.93 & 0.28 & 0.29 & 0.96 & 0.28 & 0.28 & 0.96 \\
 & $\beta_{4}$ & 0.56 & 0.55 & 0.94 & 0.75 & 0.62 & 0.91 & 0.30 & 0.29 & 0.95 & 0.30 & 0.28 & 0.94 \\
 & $\beta_{5}$ & 0.55 & 0.55 & 0.94 & 0.71 & 0.62 & 0.93 & 0.30 & 0.29 & 0.94 & 0.30 & 0.28 & 0.94 \\
\bottomrule
\end{tabular}}
\endgroup
\end{table}

Table~\ref{tab:sim_cumh_os_c4} reports empirical and estimated
standard errors, pointwise coverage probabilities, and
simultaneous confidence-band coverage for the target cumulative
baseline hazard under Settings~1--4. Cox-SieveTL substantially
improves inferential precision over \textit{Coxph(Target)},
with the largest gains for small target samples and at later
event-time quantiles. For example, under Setting~1 with $n_0=50$, Cox-SieveTL reduces the empirical standard errors by approximately 48\% at $q_{20}$ and 64\% at $q_{80}$. Importantly, these
precision gains are accompanied by markedly improved pointwise
coverage: at $q_{80}$, coverage increases from 87.4\% for
\textit{Coxph(Target)} to 95.1\% for Cox-SieveTL, while at
$q_{20}$ it increases from 82.4\% to 96.5\%. Substantial
improvements persist under source--target heterogeneity,
including baseline-hazard shift (Setting~4). The estimated
standard errors generally agree with empirical variability.
Simultaneous confidence-band coverage also improves and is generally close to the nominal 95\% level. 
Additional
results under heavier censoring are reported in
Section~\ref{sec:add_inference} of the Supplementary Material.

\begin{table}[!htbp]
\centering
\caption{Inference for the target cumulative baseline hazard
under Settings~1--4 ($c_1=4$): Monte Carlo empirical standard
errors (EmpSE), median estimated standard errors (MedSE), and empirical coverage
probabilities (CP) of nominal 95\% pointwise confidence
intervals at target event-time quantiles $q_{20},\ldots,q_{80}$.
The SCB rows report CP for nominal 95\% simultaneous confidence
bands. Entries correspond to $n_0=50$ and $n_0=200$, with
$n_{\mathcal A}=600$ for Cox-SieveTL. Target-only results
are identical across settings; Monte Carlo biases are omitted
because they are small relative to EmpSE.}
\label{tab:sim_cumh_os_c4}

\begingroup
\scriptsize
\setlength{\tabcolsep}{2.5pt}
\renewcommand{\arraystretch}{0.80}

\resizebox{\textwidth}{!}{%
\begin{tabular}{@{}llcccccc|cccccc@{}}
\toprule
& & \multicolumn{6}{c|}{$n_0=50$} & \multicolumn{6}{c}{$n_0=200$} \\
\cmidrule(lr){3-8}\cmidrule(lr){9-14}
& & \multicolumn{3}{c}{Cox-SieveTL} & \multicolumn{3}{c|}{\textit{Coxph(Target)}}
  & \multicolumn{3}{c}{Cox-SieveTL} & \multicolumn{3}{c}{\textit{Coxph(Target)}} \\
\cmidrule(lr){3-5}\cmidrule(lr){6-8}\cmidrule(lr){9-11}\cmidrule(lr){12-14}
Setting & Time & EmpSE & MedSE & CP & EmpSE & MedSE & CP & EmpSE & MedSE & CP & EmpSE & MedSE & CP \\
\midrule
\multirow{8}{*}{1}
 & $q_{20}$ & 0.11 & 0.11 & 0.97 & 0.21 & 0.12 & 0.82 & 0.06 & 0.06 & 0.97 & 0.06 & 0.06 & 0.93 \\
 & $q_{30}$ & 0.18 & 0.18 & 0.96 & 0.37 & 0.18 & 0.84 & 0.09 & 0.09 & 0.97 & 0.10 & 0.09 & 0.93 \\
 & $q_{40}$ & 0.25 & 0.25 & 0.96 & 0.56 & 0.26 & 0.85 & 0.12 & 0.13 & 0.96 & 0.14 & 0.12 & 0.94 \\
 & $q_{50}$ & 0.32 & 0.34 & 0.97 & 0.78 & 0.35 & 0.85 & 0.17 & 0.17 & 0.96 & 0.19 & 0.17 & 0.93 \\
 & $q_{60}$ & 0.42 & 0.44 & 0.97 & 1.10 & 0.50 & 0.86 & 0.22 & 0.23 & 0.96 & 0.26 & 0.23 & 0.93 \\
 & $q_{70}$ & 0.58 & 0.59 & 0.97 & 1.48 & 0.66 & 0.86 & 0.30 & 0.30 & 0.95 & 0.36 & 0.30 & 0.93 \\
 & $q_{80}$ & 0.80 & 0.80 & 0.95 & 2.20 & 0.88 & 0.87 & 0.41 & 0.41 & 0.95 & 0.49 & 0.41 & 0.93 \\
 & SCB & -- & -- & 0.94 & -- & -- & 0.80 & -- & -- & 0.95 & -- & -- & 0.93 \\
\midrule
\multirow{8}{*}{2}
 & $q_{20}$ & 0.11 & 0.11 & 0.97 & 0.21 & 0.12 & 0.82 & 0.05 & 0.06 & 0.97 & 0.06 & 0.06 & 0.93 \\
 & $q_{30}$ & 0.17 & 0.17 & 0.96 & 0.37 & 0.18 & 0.84 & 0.08 & 0.09 & 0.97 & 0.10 & 0.09 & 0.93 \\
 & $q_{40}$ & 0.24 & 0.24 & 0.96 & 0.56 & 0.26 & 0.85 & 0.12 & 0.12 & 0.97 & 0.14 & 0.12 & 0.94 \\
 & $q_{50}$ & 0.31 & 0.33 & 0.97 & 0.78 & 0.35 & 0.85 & 0.16 & 0.17 & 0.97 & 0.19 & 0.17 & 0.93 \\
 & $q_{60}$ & 0.40 & 0.43 & 0.97 & 1.10 & 0.50 & 0.86 & 0.21 & 0.22 & 0.96 & 0.26 & 0.23 & 0.93 \\
 & $q_{70}$ & 0.54 & 0.57 & 0.97 & 1.48 & 0.66 & 0.86 & 0.28 & 0.29 & 0.95 & 0.36 & 0.30 & 0.93 \\
 & $q_{80}$ & 0.75 & 0.78 & 0.96 & 2.20 & 0.88 & 0.87 & 0.38 & 0.40 & 0.96 & 0.49 & 0.41 & 0.93 \\
 & SCB & -- & -- & 0.96 & -- & -- & 0.80 & -- & -- & 0.96 & -- & -- & 0.93 \\
\midrule
\multirow{8}{*}{3}
 & $q_{20}$ & 0.11 & 0.11 & 0.97 & 0.21 & 0.12 & 0.82 & 0.06 & 0.06 & 0.96 & 0.06 & 0.06 & 0.93 \\
 & $q_{30}$ & 0.17 & 0.17 & 0.96 & 0.37 & 0.18 & 0.84 & 0.09 & 0.09 & 0.97 & 0.10 & 0.09 & 0.93 \\
 & $q_{40}$ & 0.24 & 0.24 & 0.96 & 0.56 & 0.26 & 0.85 & 0.12 & 0.12 & 0.96 & 0.14 & 0.12 & 0.94 \\
 & $q_{50}$ & 0.31 & 0.32 & 0.97 & 0.78 & 0.35 & 0.85 & 0.16 & 0.17 & 0.96 & 0.19 & 0.17 & 0.93 \\
 & $q_{60}$ & 0.40 & 0.43 & 0.97 & 1.10 & 0.50 & 0.86 & 0.22 & 0.22 & 0.96 & 0.26 & 0.23 & 0.93 \\
 & $q_{70}$ & 0.56 & 0.57 & 0.97 & 1.48 & 0.66 & 0.86 & 0.29 & 0.29 & 0.96 & 0.36 & 0.30 & 0.93 \\
 & $q_{80}$ & 0.80 & 0.78 & 0.94 & 2.20 & 0.88 & 0.87 & 0.40 & 0.40 & 0.95 & 0.49 & 0.41 & 0.93 \\
 & SCB & -- & -- & 0.94 & -- & -- & 0.80 & -- & -- & 0.97 & -- & -- & 0.93 \\
\midrule
\multirow{8}{*}{4}
 & $q_{20}$ & 0.16 & 0.14 & 0.95 & 0.21 & 0.12 & 0.82 & 0.06 & 0.06 & 0.96 & 0.06 & 0.06 & 0.93 \\
 & $q_{30}$ & 0.22 & 0.22 & 0.96 & 0.37 & 0.18 & 0.84 & 0.10 & 0.09 & 0.96 & 0.10 & 0.09 & 0.93 \\
 & $q_{40}$ & 0.29 & 0.31 & 0.97 & 0.56 & 0.26 & 0.85 & 0.14 & 0.14 & 0.95 & 0.14 & 0.12 & 0.94 \\
 & $q_{50}$ & 0.38 & 0.41 & 0.97 & 0.78 & 0.35 & 0.85 & 0.18 & 0.18 & 0.95 & 0.19 & 0.17 & 0.93 \\
 & $q_{60}$ & 0.50 & 0.54 & 0.97 & 1.10 & 0.50 & 0.86 & 0.25 & 0.24 & 0.95 & 0.26 & 0.23 & 0.93 \\
 & $q_{70}$ & 0.66 & 0.72 & 0.97 & 1.48 & 0.66 & 0.86 & 0.33 & 0.32 & 0.95 & 0.36 & 0.30 & 0.93 \\
 & $q_{80}$ & 0.90 & 0.99 & 0.97 & 2.20 & 0.88 & 0.87 & 0.45 & 0.44 & 0.95 & 0.49 & 0.41 & 0.93 \\
 & SCB & -- & -- & 0.94 & -- & -- & 0.80 & -- & -- & 0.95 & -- & -- & 0.93 \\
\bottomrule
\end{tabular}}
\endgroup
\end{table}

\section{Real Data Application}
\label{sec:realdata}

LORIS is a clinically interpretable score developed by
\citet{chang2024loris} to predict response to immune
checkpoint blockade (ICB) using routinely available clinical,
pathological, and genomic characteristics. In the same study,
the authors also investigated its association with overall
survival (OS) using cancer-specific Cox models, finding
statistically significant associations in most cancer types
but not in a few cohorts with small sample sizes. These
non-significant findings may reflect limited statistical
power rather than the absence of an association. We apply
Cox-SieveTL to the same multi-cohort immunotherapy dataset
to investigate whether borrowing information from related
cancer cohorts can improve estimation and inference for
the association between LORIS and OS.

\subsection{Data}

We analyze the publicly available multi-cohort immunotherapy
dataset from \citet{chang2024loris}. Following the original
study, we perform a complete-case analysis, winsorize age at
85 years, and calculate LORIS scores using the published
procedure. Following \citet{chang2024loris}, we dichotomized LORIS scores within each cancer type as high (at or above the median)
or low (below the median) before complete-case exclusions.
We exclude cancers of unknown primary due to
insufficient clinical information and central nervous system
cancer because no suitable source cohorts were identified,
leaving 15 cancer types. Each cancer type serves in turn as
the target, with the others considered as candidate sources.

All models adjust for age, year of ICB initiation, and ICB
drug class. Continuous covariates are standardized using
target training-set statistics, with preprocessing repeated
within each cross-validation fold to prevent information
leakage. Candidate sources are screened using published
5-year relative survival rates, retaining those within
20 percentage points of the target, and further selected
through target-based cross-validation (Algorithm~3,
Supplementary Material). This selection procedure does not, by itself,
provide independent target data for final inference; the fixed-set theory
does not establish validity after this data-adaptive selection. Cohort characteristics are
summarized in Table~\ref{tab:descriptive_by_dataset}.

\subsection{Regression Coefficients and Cumulative Baseline Hazards}

For estimation, we compare Cox-SieveTL with four competing methods:
\textit{Coxph(Target)}, \textit{Coxph(Combined)},
\textit{TransCox}, and \textit{CoxKL}, as in Section~4.
For inference, we focus on \textit{Coxph(Target)} as the
natural benchmark for valid target-specific inference,
for the reasons discussed in Section~4.
Tuning parameters are selected using the BIC criteria
in \eqref{eq:bic_estimation} and
\eqref{eq:bic_inverse_hessian}, with additional tuning
results provided in Figure~S.11 of the Supplementary Material.

\begin{figure}[!htbp]
\centering
\includegraphics[width=0.90\textwidth,height=0.9\textheight,
keepaspectratio]{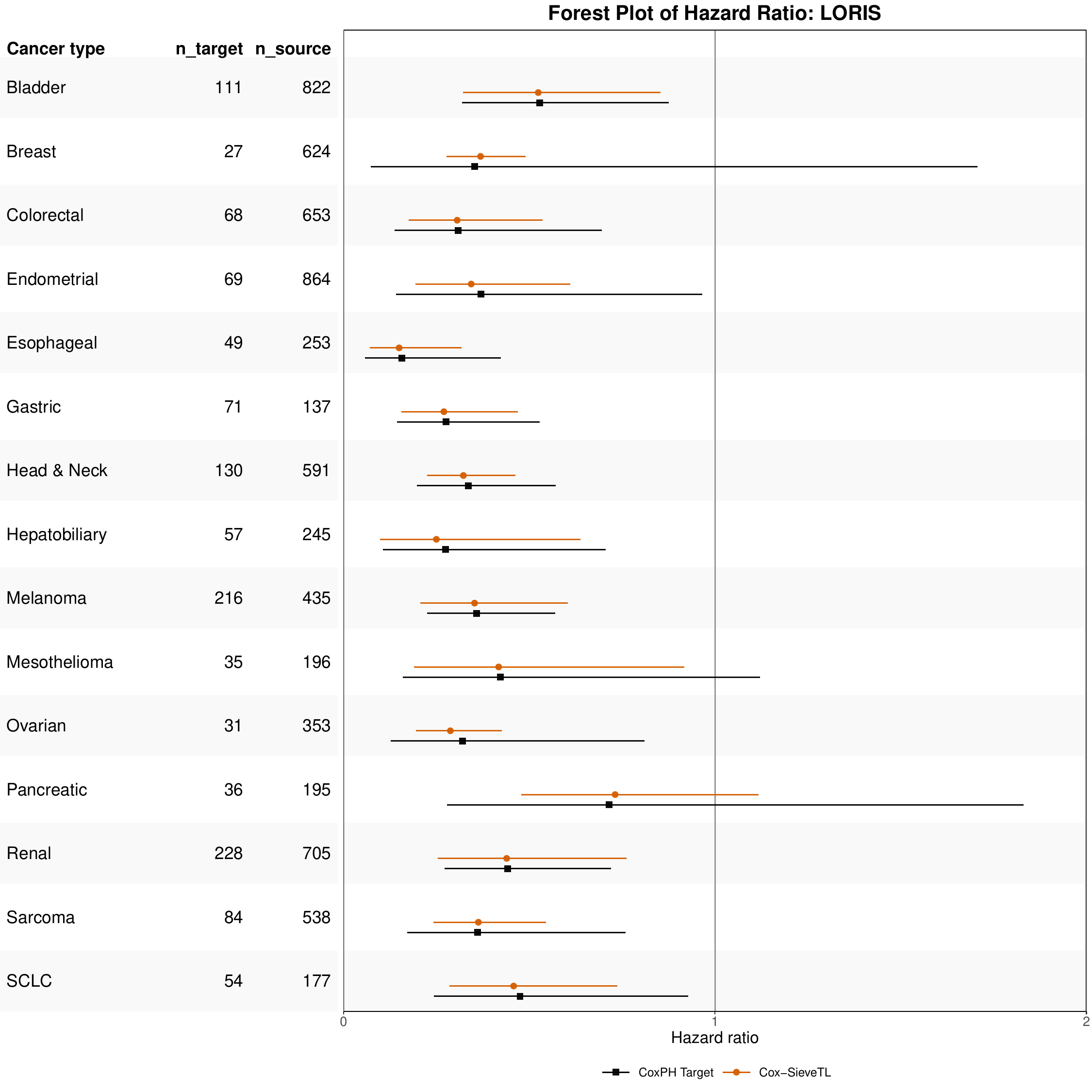}
\caption{Estimated hazard ratios for LORIS and their 95\%
confidence intervals across 15 cancer types, comparing
Cox-SieveTL with \textit{Coxph(Target)}. Points represent
hazard ratio estimates, and horizontal lines indicate
95\% confidence intervals. The vertical reference line
at hazard ratio 1 indicates no association. Target and
pooled source sample sizes are shown for each cancer type.}
\label{fig:forest}
\end{figure}

\noindent\textbf{Regression coefficient estimation and inference.}
Table~\ref{tab:loris_estimate} compares the estimated LORIS
regression coefficients for overall survival across 15 cancer
types using Cox-SieveTL and four competing methods.
Figure~\ref{fig:forest} presents the corresponding
hazard ratios and 95\% confidence intervals for Cox-SieveTL
and \textit{Coxph(Target)}. 

\begin{table}[!htbp]
\centering
\caption{Estimated LORIS regression coefficients for overall
survival across 15 cancer types, comparing Cox-SieveTL
with target-only Cox, pooled Cox, TransCox, and CoxKL.}
\label{tab:loris_estimate}

\begingroup
\footnotesize
\setlength{\tabcolsep}{5pt}
\renewcommand{\arraystretch}{0.90}

\begin{tabular}{@{}lrrrrr@{}}
\toprule
Cancer type & Cox-SieveTL & Coxph(Target) &
Coxph(Combined) & TransCox & CoxKL \\
\midrule
Bladder        & -0.64 & -0.64 & -0.91 & -0.05 & -0.80 \\
Breast         & -1.00 & -1.04 & -0.89 &  1.30 & -0.95 \\
Colorectal     & -1.18 & -1.18 & -0.83 & -0.09 & -0.96 \\
Endometrial    & -1.03 & -1.00 & -0.91 &  0.73 & -0.94 \\
Esophageal     & -1.89 & -1.85 & -1.07 & -0.09 & -1.34 \\
Gastric        & -1.31 & -1.29 & -1.30 &  0.09 & -1.32 \\
Head \& Neck   & -1.10 & -1.09 & -0.83 &  0.05 & -0.96 \\
Hepatobiliary  & -1.39 & -1.29 & -1.07 &  0.40 & -1.13 \\
Melanoma       & -1.05 & -1.03 & -0.89 &  0.11 & -0.92 \\
Mesothelioma   & -0.87 & -0.86 & -1.05 &  0.10 & -0.99 \\
Ovarian        & -1.25 & -1.14 & -0.97 & -0.01 & -1.10 \\
Pancreatic     & -0.31 & -0.34 & -1.05 &  0.19 & -0.66 \\
Renal          & -0.82 & -0.82 & -0.91 &  0.04 & -0.90 \\
Sarcoma        & -1.01 & -1.02 & -0.81 & -0.17 & -0.91 \\
SCLC           & -0.76 & -0.74 & -1.05 & -0.13 & -0.94 \\
\bottomrule
\end{tabular}

\endgroup
\end{table}

Cox-SieveTL yields consistently negative coefficient
estimates that closely agree with those from
\textit{Coxph(Target)}. For example, the estimates are
$-1.00$ versus $-1.04$ for breast cancer, $-0.87$
versus $-0.86$ for mesothelioma, and $-0.82$ versus
$-0.82$ for renal cancer. In contrast, \textit{TransCox}
produces substantially attenuated estimates and even
reverses their signs in several cancers, including
breast ($1.30$) and endometrial ($0.73$) cancers.
Naive pooling also yields notable deviations,
particularly for esophageal ($-1.07$ versus $-1.85$)
and pancreatic ($-1.05$ versus $-0.34$) cancers.

As shown in the forest plot in Figure~\ref{fig:forest},
Cox-SieveTL generally yields comparable or narrower
95\% confidence intervals than \textit{Coxph(Target)},
with more pronounced improvements in smaller cohorts.
Most notably, Cox-SieveTL identifies statistically
significant negative associations between LORIS and
overall survival in breast cancer ($n_0=27$) and
mesothelioma ($n_0=35$), whereas the corresponding
target-only analyses do not reach statistical significance.
These findings are consistent with the negative
associations observed in most other cancer types and
suggest that borrowing information from related cohorts
may improve inferential precision when target samples
are limited, consistent with our simulation findings.

\medskip
\begin{figure}[htbp]
\centering
\includegraphics[width=0.95\textwidth]{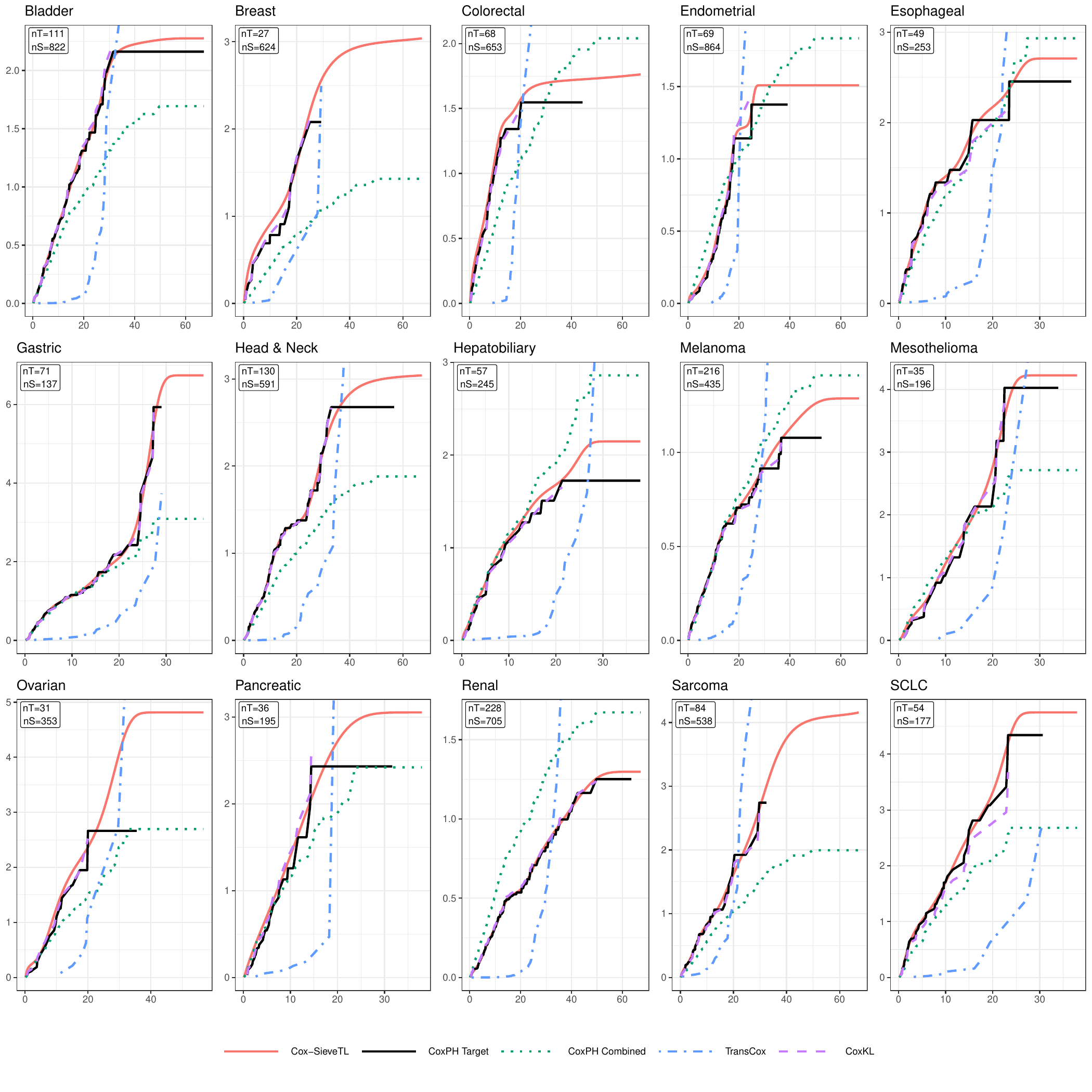}
\caption{\small Estimated cumulative baseline hazard functions for all cancer types. The black solid line denotes the CoxPH model fitted on the target cohort, while colored curves correspond to Cox-SieveTL (red dashed), CoxPH fitted on the combined data (green dotted), TransCox (blue dashed), and CoxKL (purple dashed). Sample sizes for the target ($n_T$) and source ($n_S$) cohorts are displayed in each panel.}
\label{fig:cum_all}
\end{figure}

\medskip
\noindent\textbf{Cumulative baseline-hazard estimation.}
Figure~\ref{fig:cum_all} compares cumulative baseline-hazard
estimates across the 15 cancer types. Cox-SieveTL generally
tracks \textit{Coxph(Target)} over the observed target
follow-up period while providing smoother estimates.
This agreement is particularly evident in bladder, gastric,
head and neck, and mesothelioma cancers. In contrast,
\textit{TransCox} exhibits markedly different trajectories
in several cohorts, including delayed increases followed
by sharp rises in breast, esophageal, and pancreatic
cancers. Naive pooling also produces substantial
departures from target-only estimates in some cohorts,
such as breast, sarcoma, and hepatobiliary cancers.
Moreover, Cox-SieveTL provides smooth cumulative-hazard
estimates beyond the realized target follow-up range
when information from source cohorts is available,
as illustrated by breast, ovarian, and pancreatic cancers.
Overall, Cox-SieveTL more closely preserves target-specific
cumulative-hazard patterns than \textit{TransCox} and naive pooling,
both of which exhibit substantial deviations in several cancer types.
An additional practical advantage is the use of source follow-up
information to extend estimation and construct confidence intervals
beyond the realized target range, where conventional target-only Cox
analysis has no additional observed follow-up information. 

\medskip
\noindent\textbf{Conditional survival prediction and inference.}
To illustrate conditional survival estimation and inference,
we consider the low- and high-LORIS groups within each cancer, coded as 0 and 1,
respectively.
Continuous adjustment covariates (age and ICB initiation
year) are fixed at their sample means, and categorical
covariates (ICB drug class) at their modal categories.

\begin{figure}[!htbp]
\centering
\includegraphics[
    width=0.95\textwidth,
    height=0.75\textheight,
    keepaspectratio
]{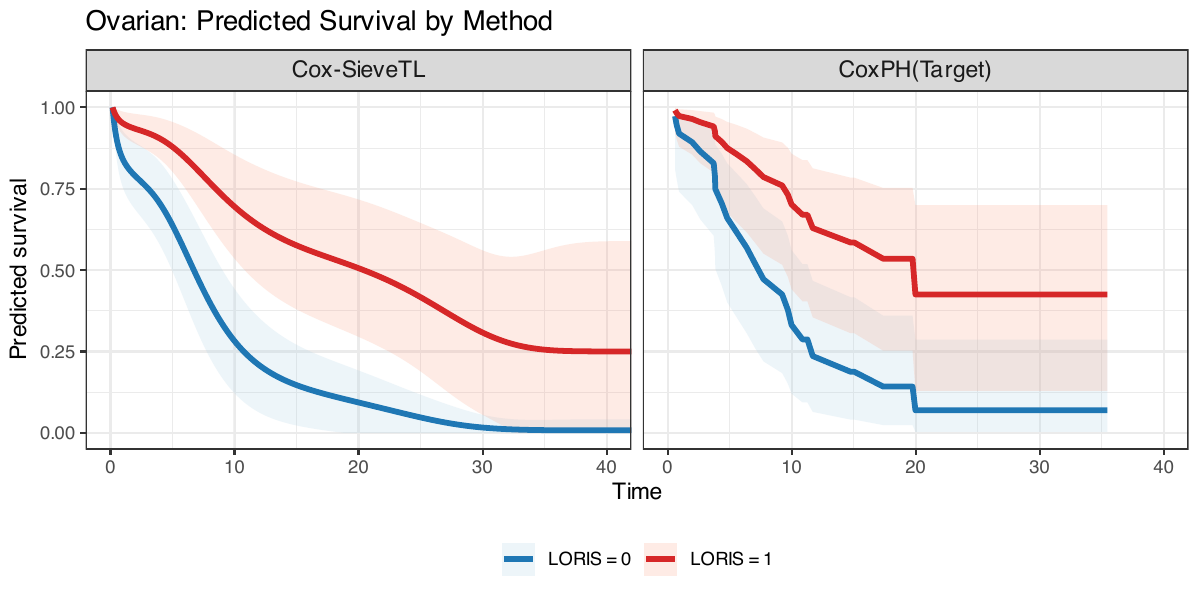}
\caption{Predicted conditional survival curves for ovarian
cancer at low (LORIS = 0, blue) and high (LORIS = 1,
red) LORIS levels, comparing Cox-SieveTL (left) with
\textit{Coxph(Target)} (right). Shaded regions represent
95\% pointwise confidence intervals. Other covariates
are fixed at representative values.}
\label{fig:pre_ovarian}
\end{figure}

Figure~\ref{fig:pre_ovarian} compares the estimated
conditional survival curves and 95\% pointwise confidence
intervals for ovarian cancer using Cox-SieveTL and
\textit{Coxph(Target)}. Both methods suggest higher
survival probabilities at the higher LORIS group.
However, Cox-SieveTL yields narrower confidence
intervals, particularly at later follow-up times,
and a clearer separation between the two survival
curves. Similar patterns are observed across other
cancer types (Figure~\ref{fig:surv_pred} in the
Supplementary Material), with Cox-SieveTL generally
providing comparable or narrower confidence intervals
than target-only Cox analysis. These illustrative
results suggest that information borrowing can improve
the precision of conditional survival estimation and
inference, particularly when target data are limited.

\section{Discussion}
\label{sec:discussion}

We developed Cox-SieveTL, a sieve-based transfer learning
framework for continuous-time right-censored data that
jointly leverages regression and baseline-hazard information
while accommodating source--target heterogeneity.
We established refined convergence rates for the target
regression coefficients and cumulative baseline hazard
under a growing-dimensional sieve and developed
asymptotically valid one-step inference for regression
coefficients and survival functionals. Simulation studies
demonstrated substantial improvements in estimation and
inferential precision, particularly for cumulative baseline
hazards and small target samples, while maintaining
generally satisfactory pointwise coverage. The multi-cohort
immunotherapy application further illustrated these
benefits, identifying statistically significant associations
with overall survival in two additional small cancer cohorts,
consistent with findings in most other cancer types.
The additive sieve-based full likelihood also facilitates
privacy-preserving federated learning by enabling
aggregation of cohort-specific statistics without
global risk-set calculations, thereby reducing
potential disclosure of sensitive information
across sites.

Several directions for future research merit consideration.
First, our theoretical results assume a fixed set of source
populations and do not account for uncertainty arising
from data-adaptive source selection, as used in Algorithm~3.
Developing inference procedures that accommodate source
selection based on target outcomes remains an important
direction. Second, we adopt a log-baseline hazard sieve
parameterization for simplicity, although its regularity
conditions may not hold for certain hazard functions,
such as Weibull hazards near $t=0$. Our framework can
naturally accommodate alternative sieve parameterizations,
such as directly modeling the baseline hazard using
M-splines with nonnegative coefficients, with appropriate
modifications to the asymptotic theory (see Remark~\ref{rem:splineassum}).
Third, extending Cox-SieveTL to high-dimensional regression
settings through additional regularization and to latent-class
models that accommodate unobserved within-cohort
heterogeneity would broaden its applicability.
Fourth, extending estimation and inference to time-dependent
covariates, particularly for survival probabilities
conditional on covariate trajectories, warrants further
investigation. Finally, developing communication-efficient
federated algorithms would reduce the multiple rounds of
communication required by the current Newton--Raphson
procedure and facilitate implementation across sites.
% \begin{funding}
% This research was partially supported by National Institutes of Health (P30 CA-16042, UL1TR000124-02, and P01AT003960, GL; R35GM141798, HZ; R01HG006139, HZ and JJZ; R21HL150374, JJZ; R01DK142026, GL, HZ, and JJZ) and the National Science Foundation (DMS-2054253, HZ and JJZ; IIS-2205441, GL, HZ, and JJZ). 
% \end{funding}

\section*{Funding}
This research was partially supported by National Institutes of Health (P30 CA-16042, UL1TR000124-02, and P01AT003960, GL; R35GM141798, HZ; R01HG006139, HZ and JJZ; R21HL150374, JJZ; R01DK142026, GL, HZ, and JJZ) and the National Science Foundation (DMS-2054253, HZ and JJZ; IIS-2205441, GL, HZ, and JJZ).

% \section{Data Availability Statement}\label{data-availability-statement}

% Deidentified data have been made available at the following URL: XX.

% \phantomsection\label{supplementary-material}
% \bigskip

% \begin{center}

% {\large\bf SUPPLEMENTARY MATERIAL}

% \end{center}

% \begin{description}
% \item[Title:]
% Brief description. (file type)
% \item[R-package for MYNEW routine:]
% R-package MYNEW containing code to perform the diagnostic methods
% described in the article. The package also contains all datasets used as
% examples in the article. (GNU zipped tar file)
% \item[HIV data set:]
% Data set used in the illustration of MYNEW method in
% Section~\ref{sec-verify} (.txt file).
% \end{description}

% \section{BibTeX}\label{bibtex}

% We encourage you to use BibTeX. If you have, please feel free to use the
% package natbib with any bibliography style you're comfortable with. The
% .bst file agsm has been included here for your convenience. 

\bibliography{bibliography}

\end{document}